\documentclass[10pt,reqno]{amsart}

\usepackage[T1]{fontenc}
\usepackage[utf8]{inputenc}
\usepackage{lmodern}
\usepackage{amsmath,amssymb,amsthm,mathtools,mathrsfs}
\usepackage{cite}
\usepackage{enumerate}
\usepackage{microtype}
\usepackage[
colorlinks=true,
linkcolor=blue,
citecolor=blue,
urlcolor=blue,
]{hyperref}

\numberwithin{equation}{section}

\newtheorem{theorem}{Theorem}[section]
\newtheorem{proposition}[theorem]{Proposition}
\newtheorem{lemma}[theorem]{Lemma}
\newtheorem{corollary}[theorem]{Corollary}

\theoremstyle{definition}

\theoremstyle{remark}
\newtheorem{remark}[theorem]{Remark}
\theoremstyle{plain}
\newcommand{\R}{\mathbb R}
\newcommand{\F}{\mathcal F}

\newcommand{\Lip}{\operatorname{Lip}}
\newcommand{\Lipz}{\operatorname{Lip}_0}
\newcommand{\spn}{\overline{\operatorname{span}}}
\newcommand{\HH}{\mathcal H}

\newcommand{\norm}[1]{\lVert#1\rVert}
\newcommand{\supp}{\operatorname{supp}}
\newcommand{\id}{\operatorname{id}}
\title[Geometric rigidity of Lipschitz-free spaces]{Geometric rigidity of Lipschitz-free spaces over Banach spaces}
\author{Longfa Sun}
\address[L. Sun]{Hebei Key Laboratory of Physics and Energy Technology, School of Mathematics and Physics, North China Electric Power University, Baoding, 071003, China}
\email{sun.longfa@ncepu.edu.cn}

\author{Yinghua Sun}
\address[Y. Sun]{School of Mathematical Sciences, Xiamen University, Xiamen 361005, China}
\email{sunak87@163.com}

\thanks{
This work is supported by the Fundamental Research Funds for the Central Universities (Grant no. 2025MS178).}
\date{}
\makeatletter
\@namedef{subjclassname@2020}{2020 Mathematics Subject Classification}
\makeatother

\newcommand{\Vext}{V_{\mathrm{ext}}}
\newcommand{\Gext}{G_{\mathrm{ext}}}
\newcommand{\Mol}{\operatorname{Mol}}

\begin{document}

\begin{abstract}
Let $E$ be a real Banach space of dimension at least two. We prove that $E$ is Lipschitz-free rigid, that is,  every surjective linear isometry $T$ of its Lipschitz-free space $\F(E)$ has the form
\[
T(\delta(x)-\delta(y))
=\varepsilon a\bigl(\delta(g(x))-\delta(g(y))\bigr)
\quad (x,y\in E),
\]
where $\delta(x)$ denotes evaluation at $x$, $\varepsilon\in\{-1,1\}$, $a>0$ and $g:E\to E$ is a surjection satisfying $\norm{x-y}=a\norm{g(x)-g(y)}$. This answers two questions of C\'uth, Doucha and Titkos. More generally, we classify the surjective linear isometries between the free spaces over any two real Banach spaces of dimension at least two. In all dimensions, two real Banach spaces are linearly isometric if and only if their free spaces are linearly isometric. The key step is to recognize normalized molecules even though the unit ball of the free space has no extreme points. We use copies of $L_1(K)$ for compact nowhere dense sets $K\subseteq\R$ to choose optimal currents consistently along each affine line. For a triangle with affinely noncollinear vertices, the sum of the three oriented currents is a positive multiple of the current of a Jordan curve. Each side corresponds to a subarc. Taking its boundary and normalizing recovers the image of the corresponding molecule.
\end{abstract}
\maketitle

\section{Introduction}\label{S1}

Let $(M,d)$ be a metric space with a distinguished point $0$. We write $\Lipz(M)$ for the space of real-valued Lipschitz functions on $M$ that vanish at $0$, with the norm
\[
\norm{f}_{\Lip}=\sup_{x\ne y}\frac{|f(x)-f(y)|}{d(x,y)}.
\]
Its canonical predual is the Lipschitz-free space
\[
\F(M)=\spn\{\delta(x):x\in M\}\subseteq\Lipz(M)^*,
\quad \langle f,\delta(x)\rangle=f(x).
\]
The map $\delta$ embeds $M$ isometrically into $\F(M)$. For every Banach space $X$, each Lipschitz map $f:M\to X$ with $f(0)=0$ extends uniquely along $\delta$ to a bounded linear operator $\widehat f:\F(M)\to X$ with $\norm{\widehat f}=\Lip(f)$ (see Godefroy and Kalton~\cite{GK} and Weaver~\cite{Weaver}). We ask when every surjective linear isometry of $\F(M)$ comes from a map of $M$ onto itself.

For $a>0$, an \emph{$a$-dilation} is a map $g:M\to M$ such that
\[
d(x,y)=a\,d(g(x),g(y))\quad (x,y\in M).
\]
Every surjective $a$-dilation $g$ induces a surjective linear isometry of $\F(M)$ by the rule
\[
\delta(x)\longmapsto a\bigl(\delta(g(x))-\delta(g(0))\bigr).
\]
The correction term allows $g$ to move the base point. Following C\'uth, Doucha and Titkos~\cite[Definition~4.1]{CDT}, we call $M$ \emph{Lipschitz-free rigid} if for every surjective real linear isometry $T$ of $\F(M)$ there are a sign $\varepsilon\in\{-1,1\}$, a number $a>0$ and a surjective $a$-dilation $g:M\to M$ such that
\begin{equation}\label{E1.1}
T(\delta(x)-\delta(y))=\varepsilon a\bigl(\delta(g(x))-\delta(g(y))\bigr)
\quad (x,y\in M).
\end{equation}

The following three-point example shows how a surjective linear isometry can fail to have the form \eqref{E1.1}. Take $M=\{0,1,2\}$ with the usual metric and let $u:=\delta(1)$ and $v:=\delta(2)-\delta(1)$. The increments $f(1)$ and $f(2)-f(1)$ of a function in the unit ball of $\Lipz(M)$ range independently over $[-1,1]$. Hence
\[
\norm{\alpha u+\beta v}=|\alpha|+|\beta|
\quad(\alpha,\beta\in\R).
\]
The isometry that fixes $u$ and sends $v$ to $-v$ maps $\delta(2)$ to $u-v$. The two-point differences lie on the three lines $\R u$, $\R v$ and $\R(u+v)$, and $u-v$ lies on none of them. Thus this isometry fails to preserve even the directions of two-point differences.

One way to identify these directions is to use the extreme structure of the unit ball (see Mayer-Wolf~\cite{MW} and Weaver~\cite{Weaver}). For distinct $x,y\in M$, let
\[
m_{x,y}:=\frac{\delta(x)-\delta(y)}{d(x,y)},\quad
\Mol(M):=\{m_{x,y}:x,y\in M,\ x\ne y\}.
\]
We call $m_{x,y}$ a \emph{normalized elementary molecule}. It is a \emph{preserved extreme point} if its canonical image is extreme in the bidual unit ball. For a characterization, see Aliaga and Guirao~\cite[Theorem~4.1]{AG}. C\'uth, Doucha and Titkos~\cite[Section~2.2]{CDT} associate a graph $\Gext(M)$ to $M$ by joining $x$ to $y$ whenever $m_{x,y}$ is a preserved extreme point. The vertex set of this graph is
\[
\Vext(M)=\bigcup\bigl\{\{x,y\}:x\ne y,\ m_{x,y}\text{ is a preserved extreme point of }B_{\F(M)}\bigr\}.
\]
Following C\'uth, Doucha and Titkos~\cite[Definitions~3.1 and~3.6]{CDT}, we call $M$ a \emph{weak Prague space} if $\Gext(M)$ is connected and $\Vext(M)$ is dense in $M$. For complete weak Prague spaces, they proved that three-connectivity of $\Gext(M)$ implies Lipschitz-free rigidity~\cite[Theorem~4.9]{CDT}. They applied this result to nonabelian Carnot groups with a metric induced by a homogeneous horizontally strictly convex norm~\cite[Theorem~7.1]{CDT}. For an unbounded complete metric space $(M,d)$, C\'uth and Kalenda~\cite[Theorem~6.3 and its proof]{CK} used the same graph theorem to establish rigidity for the truncated metric $\min\{d,1\}$.

What happens when the endpoints of the preserved extreme molecules fail to be dense? We consider two questions of C\'uth, Doucha and Titkos~\cite[Section~8.2]{CDT}, retaining their numbering.
\begin{enumerate}[{\textbf{Question}} 1.]
\item\label{question:vertices} Can a Lipschitz-free rigid metric space $M$ satisfy $\overline{\Vext(M)}\ne M$?
\item\label{question:normed} For $d\geq2$, is $\R^d$ Lipschitz-free rigid under the Euclidean metric or under the Manhattan metric?
\end{enumerate}

An affirmative answer to Question~\ref{question:normed} implies an affirmative answer to Question~\ref{question:vertices}. Indeed, if $x,y$ are distinct points of a normed space $E$ and $z=(x+y)/2$, then
\[
m_{x,y}=\frac{1}{2}m_{x,z}+\frac{1}{2}m_{z,y}.
\]
The two molecules on the right are distinct. Thus no normalized elementary molecule is extreme, and $\Vext(E)=\varnothing$. In particular, any Lipschitz-free rigid normed space of positive dimension answers Question~\ref{question:vertices}.

For every nonzero Banach space $E$, the unit ball of $\F(E)$ has no extreme points at all. This follows from completeness and geodesicity by a result of Aliaga, Perneck\'a and Smith~\cite[Corollary~3.4]{APS}. Their rigidity theorem for complete concave metric spaces~\cite[Theorem~3.6]{APS} does not apply here, since every pair of distinct points in $E$ has a midpoint.

For complete metric spaces $M$ and $N$, an argument of Weaver~\cite[Lemma~3.54 and Theorem~3.55]{Weaver}, in the form stated by Aliaga, Perneck\'a and Smith~\cite[Proposition~3.7]{APS}, reduces the classification of surjective linear isometries $T:\F(M)\to\F(N)$ to proving that
\[
T(\Mol(M))=\Mol(N).
\]
Once this equality holds, $T$ is induced by a surjective similarity, up to a sign and the corresponding change of scale. Our main task is therefore to recognize the normalized molecules when the unit ball of the free space has no extreme points.

All Banach spaces in this paper are real. For the norm metric we obtain the following classification.

\begin{theorem}\label{L1.1}
Let $E$ be a real Banach space with $\dim E\geq2$. For every surjective linear isometry $T:\F(E)\to\F(E)$ there exist $\varepsilon\in\{-1,1\}$, $a>0$ and a surjective $a$-dilation $g:E\to E$ such that
\begin{equation}\label{E1.2}
T(\delta(x)-\delta(y))
=\varepsilon a\bigl(\delta(g(x))-\delta(g(y))\bigr)
\quad(x,y\in E).
\end{equation}
Conversely, for each such choice of $\varepsilon$, $a$ and $g$, the prescription in \eqref{E1.2} extends uniquely to a surjective linear isometry of $\F(E)$.
\end{theorem}

We prove a two-space version of Theorem~\ref{L1.1}. If $E$ and $X$ both have dimension at least two, every surjective linear isometry from $\F(E)$ onto $\F(X)$ is induced, up to sign and scale, by an affine similarity from $E$ onto $X$ (Corollary~\ref{L4.8}). The dimension assumption is essential for this description of the operators. For arbitrary real Banach spaces $E$ and $X$, however, $\F(E)$ and $\F(X)$ are linearly isometric if and only if $E$ and $X$ are linearly isometric (Corollary~\ref{L4.9}).

Theorem~\ref{L1.1} applies in particular to the classical sequence and function spaces.
\begin{corollary}\label{L1.2}
For $d\geq2$ and $1\leq p\leq\infty$, the spaces $\ell_p^d$, $\ell_p$ and $L_p[0,1]$ are Lipschitz-free rigid. The same holds for $c_0$.
\end{corollary}

The cases $p=2$ and $p=1$ of Corollary~\ref{L1.2} answer Question~\ref{question:normed} for every $d\geq2$. In particular, the Euclidean plane answers Question~\ref{question:vertices} with $\Vext(\R^2)=\varnothing$.

Combining Theorem~\ref{L1.1} with the strongly unique predual theorem of Aliaga, C\'uth and Vico~\cite[Theorem~1.1]{ACV}, we obtain strong Lipschitz-free rigidity in the sense of \cite[Definition~4.1 and Remark~4.2]{CDT} (Corollary~\ref{L4.10}).

To see how one might recognize molecules, consider an affine line in $E$. The closed linear span of the two-point differences on this line is isometric to $L_1(\R)$. A natural question is whether both summands in every norm-additive decomposition of a vector in this subspace must also belong to it. This can fail even for the horizontal axis in $\ell_\infty^2$. Indeed, for
\[
x=(0,0),\quad y=(1,0),\quad z=\Bigl(\frac{1}{2},\frac{1}{2}\Bigr)
\]
we have
\[
\delta(y)-\delta(x)=(\delta(y)-\delta(z))+(\delta(z)-\delta(x)),
\]
and the two terms have norm $1/2$ each. The second coordinate function annihilates all differences on the horizontal axis and is nonzero on both summands.

The situation changes if we consider only those functions in $L_1(\R)$ that vanish almost everywhere outside a compact nowhere dense set $K$. In any norm-additive decomposition of a vector in the resulting copy of $L_1(K)$, both summands belong to that same copy (Lemma~\ref{pieces}). This property is preserved by surjective linear isometries. Since countably many disjoint sets of this kind cover the parameter axis up to a null set, we can study the image of the entire copy of $L_1(\R)$ one piece at a time.

We use one-dimensional metric currents to study the images of these subspaces. In finite dimensions, C\'uth, Kalenda and Kaplick\'y~\cite[Theorem~1.1]{CKK} represented the free space over an open convex domain as a quotient of a space of integrable vector fields. In Section~\ref{S2} we consider a separable Banach space $E$ and represent each $u\in\F(E)$ as the boundary of a current of mass $\norm{u}$ (Proposition~\ref{existscurrent}). If $Y\subseteq\F(E)$ is a linearly isometric copy of an $L_1$ space with the closure property described above, this optimal current is unique for each $u\in Y$ and depends linearly on $u$ (Theorem~\ref{optimalY}). The boundary remains in $Y$ after multiplication of the current by any integrable weight.

In Section~\ref{S3} we prove that the optimal currents associated with $Y$ are rectifiable. We first complete a current to a cycle in a larger space by a method developed independently by Arroyo-Rabasa and Bouchitt\'e~\cite{ARB} and Bate, Caputo, Tak\'a\v c, Valentine and Wald~\cite{Bate}. We then apply the path decomposition of Paolini and Stepanov~\cite{PSZ} to this cycle. For $u\in Y$, taking the boundary of the weighted current defines an isometry from the space of integrable weights onto the closed linear span of the summands in norm-additive decompositions of $u$ (Corollary~\ref{rangeQS}). We use the path decomposition again in Theorem~\ref{jordan}. If the only integrable weights that preserve the closedness of a nonzero rectifiable cycle are constant almost everywhere, then this cycle is a multiple of the current of a single Jordan curve.

In Section~\ref{S4} we use one linear operator for each affine line to assign optimal currents to all its subsegments. For a triangle with affinely noncollinear vertices, the sum of the three oriented currents satisfies the hypotheses of Theorem~\ref{jordan}. By subdividing a side and estimating the diameters of the resulting supports, we show that the current of the side is a constant multiple of the current of a subarc. Taking its boundary and normalizing, we obtain a molecule. We apply this argument to both $T$ and $T^{-1}$, first for separable spaces and then on suitably chosen pairs of separable subspaces. This proves $T(\Mol(E))=\Mol(X)$ and hence Theorem~\ref{L1.1}. We conclude with the consequences of the classification and a one-dimensional counterexample.

\section{Optimal currents and subspaces of the free space}\label{S2}

Throughout this section, $E$ is a separable real Banach space of arbitrary dimension. We shall represent each $u\in\F(E)$ as the boundary of a current of mass $\norm{u}$. To prove uniqueness on certain subspaces, we first study how these subspaces behave under norm-additive decompositions.

\subsection{Norm-additive decompositions on a line}

For $u\in\F(E)$ and a real-valued Lipschitz function $f$ on $E$, we write
\[
u(f):=\langle f-f(0),u\rangle.
\]
On each norm ball of $\Lipz(E)$ the weak$^*$ topology agrees with the topology of pointwise convergence. Indeed, the evaluations span a dense subspace of the predual. In particular,
\begin{equation}\label{weakY}
f_n\to f\ \text{pointwise},\quad \sup_n\Lip(f_n)<\infty
\quad\Longrightarrow\quad u(f_n)\to u(f).
\end{equation}
This observation applies to any pointed metric space.

For $x,y\in E$ and a nonempty set $A\subseteq E$, let
\[
e_{x,y}:=\delta(x)-\delta(y),\quad
D(A):=\spn\{e_{x,y}:x,y\in A\}.
\]
With any $p\in A$ as base point, we identify $\F(A)$ isometrically with $D(A)$ by sending the evaluation at $x$ to $e_{x,p}$ (see \cite[Section~2]{GK} and \cite{Weaver}). Indeed, every real-valued $L$-Lipschitz function $f$ on $A$ has the McShane extension
\[
\widetilde f(z):=\inf_{x\in A}\{f(x)+L\norm{z-x}\}\quad(z\in E)
\]
with the same Lipschitz bound. Since the annihilator of $D(A)$ consists of the functions in $\Lipz(E)$ that are constant on $A$, the Hahn--Banach theorem implies
\begin{equation}\label{annY}
u\in D(A)\quad\Longleftrightarrow\quad
u(f)=0\ \text{for every Lipschitz } f \text{ constant on }A.
\end{equation}

We use the following notation for the summands in norm-additive decompositions of $u$ and their closed linear span.
\[
I(u):=\{v\in\F(E):\norm{v}+\norm{u-v}=\norm{u}\},\quad H(u):=\spn I(u).
\]
We call a closed linear subspace $Y\subseteq\F(E)$ \emph{decomposition-closed} if
\[
I(u)\subseteq Y\quad(u\in Y).
\]
For any surjective linear isometry $T$ between free spaces,
\[
T I(u)=I(Tu),\quad T H(u)=H(Tu).
\]
Thus $TY$ is decomposition-closed whenever $Y$ is.

We first recall the identification of the free space over a line with $L_1(\R)$ (see \cite[Section~1]{Godard}). We extend functions in $L_1(B)$ by zero off the measurable set $B\subseteq\R$ and use Lebesgue measure on $\R$.

\begin{lemma}\label{lineLone}
Let $\Gamma$ be an affine line in $E$ with unit-speed parametrization
\[
\gamma(t)=x_0+t\xi\quad(t\in\R),\quad \norm{\xi}=1.
\]
There is a unique surjective linear isometry $J_\Gamma:L_1(\R)\to D(\Gamma)$ such that
\[
J_\Gamma 1_{[s,r]}=e_{\gamma(r),\gamma(s)}\quad(s\leq r).
\]
For every $h\in L_1(\R)$ and every Lipschitz function $f$ on $E$,
\[
(J_\Gamma h)(f)=\int_\R h(t)(f\circ\gamma)'(t)\,dt.
\]
For each closed interval $B\subseteq\R$ we have
\[
D(\gamma(B))=J_\Gamma L_1(B).
\]
\end{lemma}

\begin{proof}
Absolute continuity on $[s,r]$ implies
\[
e_{\gamma(r),\gamma(s)}(f)=\int_s^r(f\circ\gamma)'(t)\,dt.
\]
It follows that the value of $J_\Gamma h$ is independent of the representation of $h$ as a linear combination of interval indicators. For each such $h$ the integral formula yields
\[
|(J_\Gamma h)(f)|\leq\norm{h}_1\Lip(f).
\]
For the reverse inequality, we use the McShane extension to obtain a $1$-Lipschitz function $F$ on $E$ such that
\[
F(\gamma(t))=\int_0^t\operatorname{sgn}h(s)\,ds,\quad \operatorname{sgn}0=0.
\]
Then $(J_\Gamma h)(F)=\norm{h}_1$. By density the isometry extends uniquely to $L_1(\R)$ and still satisfies the integral formula. Its closed range contains all the generators of $D(\Gamma)$. Using only indicators with endpoints in $B$ yields the assertion for $D(\gamma(B))$.
\end{proof}

The example in the introduction shows that $D(\Gamma)$ need not be decomposition-closed, even for the horizontal axis in $\ell_\infty^2$. To find decomposition-closed subspaces of $D(\Gamma)$, we first need a lemma on extensions of Lipschitz functions. The strict inequality in its hypothesis is required separately for each pair of distinct points.

\begin{lemma}\label{extendY}
Let $C\subseteq E$ be nonempty and compact. Suppose $G:C\to\R$ satisfies
\[
|G(x)-G(y)|<\norm{x-y}\quad(x,y\in C,\ x\ne y).
\]
If $v\in\F(E)$ satisfies
\[
v(F_1)=v(F_2)
\]
for every pair of $1$-Lipschitz extensions $F_1,F_2$ of $G$ to $E$, then $v\in D(C)$.
\end{lemma}

\begin{proof}
Fix $r>0$. We shall construct a $1$-Lipschitz extension $F_r$ of $G$ with $\Lip(F_r|_{A_r})<1$, where
\[
A_r:=\{z:d(z,C)\geq r\},\quad
\eta_r:=\max_{x,y\in C}\frac{|G(x)-G(y)|}{\max\{2r,\norm{x-y}\}}.
\]
By compactness, $\eta_r<1$. Define
\[
F_r(z):=\inf_{y\in C}\{G(y)+\eta_r\norm{z-y}\}\quad(z\in A_r).
\]
For $x,y\in C$ and $z\in A_r$,
\[
\norm{z-x}+\norm{z-y}\geq\max\{2r,\norm{x-y}\}.
\]
Hence
\[
G(y)+\eta_r\norm{z-y}\geq G(x)-\eta_r\norm{z-x}.
\]
Taking the infimum over $y$ yields one inequality. Choosing $y=x$ yields the other. Together they imply
\[
|F_r(z)-G(x)|\leq\eta_r\norm{z-x}.
\]
Since $\Lip(F_r|_{A_r})\leq\eta_r$, we can prescribe $F_r=G$ on $C$ and extend $F_r$ to a $1$-Lipschitz function on $E$.

Suppose a Lipschitz function $\psi$ vanishes on $B_{2r}:=\{z:d(z,C)\leq 2r\}$. Choose $\epsilon>0$ with $\epsilon\Lip(\psi)\leq1-\eta_r$. Both functions
\[
F_\pm:=F_r\pm\epsilon\psi
\]
are $1$-Lipschitz on each of $A_r$ and $B_{2r}$. If $x\notin A_r$ and $y\notin B_{2r}$, choose $z$ on the segment from $x$ to $y$ with $d(z,C)=3r/2$. Then
\[
|F_\pm(x)-F_\pm(y)|\leq\norm{x-z}+\norm{z-y}=\norm{x-y}.
\]
Thus $F_\pm$ are $1$-Lipschitz extensions of $G$, so $2\epsilon v(\psi)=v(F_+)-v(F_-)=0$.

If we assume only that $\psi$ vanishes on $C$, let
\[
\psi_n:=\operatorname{sgn}\psi\Bigl(|\psi|-\frac{1}{n}\Bigr)_+.
\]
Since $|\psi(z)|\leq\Lip(\psi)d(z,C)$, each $\psi_n$ vanishes on some $B_{2r_n}$ with $r_n>0$. Now $\Lip(\psi_n)\leq\Lip(\psi)$ and $\psi_n\to\psi$ pointwise. By \eqref{weakY}, $v(\psi)=0$. Subtracting constants and applying \eqref{annY}, we conclude that $v\in D(C)$.
\end{proof}

For a fat Cantor set $K\subseteq[0,1]$, the function
\[
t\longmapsto\int_0^t 1_K(s)\,ds\quad (0\leq t\leq 1)
\]
is used by Aliaga, Perneck\'a and Smith~\cite[proof of Theorem~4.1]{APSC} to construct a norming function. A related example on the unit interval appears in \cite[Example~3.2]{ARZ}. For results on the support determined by Lipschitz extensions, see \cite[Section~5, in particular Proposition~5.6]{APSC}. Here we use the sign of an arbitrary $h\in L_1(K)$ in place of $1_K$. Lemma~\ref{extendY} then allows us to identify all the summands in a norm-additive decomposition of $J_\Gamma h$ for any compact nowhere dense set $K$.

\begin{lemma}\label{pieces}
Let $\gamma$ and $J_\Gamma$ be as in Lemma~\ref{lineLone}. For every nowhere dense compact set $K\subseteq\R$, the subspace $J_\Gamma L_1(K)$ is decomposition-closed. More precisely, for $h\in L_1(K)$,
\[
I(J_\Gamma h)=\{J_\Gamma(qh):q\text{ is measurable},\ 0\leq q\leq1\}
\]
and
\[
H(J_\Gamma h)=J_\Gamma L_1(\{h\ne0\}).
\]
\end{lemma}

\begin{proof}
We may assume $h\ne0$. Choose a compact interval $B$ containing $K$, let $C:=\gamma(B)$ and define
\[
G(\gamma(t)):=\int_0^t\operatorname{sgn}h(s)\,ds\quad(t\in B).
\]
Every nondegenerate subinterval of $B$ contains an open interval disjoint from $K$. Consequently,
\[
|G(\gamma(t))-G(\gamma(s))|\leq\int_s^t 1_K(\tau)\,d\tau<t-s\quad(s<t,\ s,t\in B).
\]
For any $1$-Lipschitz extension $F$ of $G$ and any $v\in I(J_\Gamma h)$, Lemma~\ref{lineLone} yields
\[
\norm{h}_1=(J_\Gamma h)(F)
=v(F)+(J_\Gamma h-v)(F)
\leq\norm{v}+\norm{J_\Gamma h-v}=\norm{h}_1.
\]
Thus $v(F)=\norm{v}$ for every such $F$. By Lemmas~\ref{extendY} and~\ref{lineLone},
\[
v\in D(C)=J_\Gamma L_1(B).
\]
Writing $v=J_\Gamma k$, we have
\[
\int_\R (|k|+|h-k|-|h|)\,dt=0.
\]
The integrand is nonnegative and vanishes exactly when $k$ lies between $0$ and $h$. Thus, if we set
\[
q(t):=\begin{cases}
\frac{k(t)}{h(t)},&h(t)\ne0,\\
0,&h(t)=0,
\end{cases}
\]
then $0\leq q\leq1$ and $k=qh$ almost everywhere. Conversely, every such $k$ satisfies the same equality. This proves the formula for $I(J_\Gamma h)$. Since $qh\in L_1(K)$, the space $J_\Gamma L_1(K)$ is decomposition-closed.

To prove the formula for $H(J_\Gamma h)$, take $k\in L_1(\{h\ne0\})$. Let $b:=k/h$ on $\{h\ne0\}$ and $b:=0$ elsewhere. Then
\[
b_n:=\max\{-n,\min\{b,n\}\},\quad
b_n h\to k\quad\text{in }L_1(\R)
\]
by dominated convergence. Applying the first formula to $b_n^+/n$ and $b_n^-/n$, we obtain $J_\Gamma(b_nh)\in\operatorname{span} I(J_\Gamma h)$. Passage to the limit proves one inclusion. The reverse inclusion follows from the formula for $I(J_\Gamma h)$ and the closedness of $J_\Gamma L_1(\{h\ne0\})$.
\end{proof}

\subsection{Metric currents and their boundaries}

Let $(X,d)$ be a complete separable metric space with base point $0$. We use $u(f)$ and $e_{x,y}$ on $X$ with the same conventions as on $E$. We write $\Lip(X)$ for the real-valued Lipschitz functions on $X$ and $\Lip_b(X)$ for the bounded ones. We use real metric $1$-currents of finite mass as in \cite[Sections~2 and~3]{AK}. Such a current is a bilinear functional
\[
S:\Lip_b(X)\times\Lip(X)\to\R.
\]
For each $h\in\Lip_b(X)$ the continuity and locality axioms read
\[
f_j\to f\ \text{pointwise},\quad \sup_j\Lip(f_j)<\infty
\quad\Longrightarrow\quad S(h,f_j)\to S(h,f)
\]
and
\[
f\text{ constant on a neighborhood of }\{h\ne0\}
\quad\Longrightarrow\quad S(h,f)=0.
\]
In addition, there must be a finite positive Borel measure $\mu$ such that
\begin{equation}\label{massY}
|S(h,f)|\leq\Lip(f)\int_X |h|\,d\mu
\quad(h\in\Lip_b(X),\ f\in\Lip(X)).
\end{equation}
The least such measure is the \emph{mass measure} $\mu_S$. We denote the Banach space of these currents by $\mathbf M_1(X)$ and its norm by
\[
\mathbf M(S):=\mu_S(X).
\]
We say that $S$ is concentrated on a Borel set $A$ if $\mu_S(X\setminus A)=0$. By minimality in \eqref{massY},
\[
\mu_{S+P}\leq\mu_S+\mu_P,\quad
|\mu_S-\mu_P|\leq\mu_{S-P}\quad(S,P\in\mathbf M_1(X)).
\]
Here the absolute value of a signed measure denotes its total variation.

For each $f\in\Lip(X)$, \eqref{massY} allows us to extend $S(\cdot,f)$ by continuity to $L_1(\mu_S)$. Indeed, for every nonempty closed set $A$ the functions $(1-n d(\cdot,A))_+$ converge to $1_A$ in $L_1(\mu_S)$, so regularity implies that $\Lip_b(X)$ is dense in $L_1(\mu_S)$. We use Borel representatives of the weights. For $a\in L_1(\mu_S)$ define
\[
(aS)(h,f):=S(ah,f),\quad
(\partial S)(f):=S(1,f),\quad Q_S(a):=\partial(aS).
\]
We call $S$ \emph{closed} if $\partial S=0$. In general $\partial S$ is a functional on $\Lip(X)$ and need not be a finite measure.

The product rule in \cite[Theorem~3.5(i)]{AK} takes the form
\begin{equation}\label{prodY}
S(h,f)+S(f,h)=S(1,hf)\quad(h,f\in\Lip_b(X)).
\end{equation}
By \cite[Theorem~3.5(ii),(iii)]{AK}, for every bounded Borel function $h$, the map $f\mapsto S(h,f)$ satisfies the continuity axiom and
\begin{equation}\label{localY}
f\text{ constant on }\{h\ne0\}\quad\Longrightarrow\quad S(h,f)=0.
\end{equation}
These assertions extend to $h\in L_1(\mu_S)$ by truncation. Indeed, let $h_n:=h1_{\{|h|\leq n\}}$. If $f_j\to f$ pointwise and $L:=\sup_j\Lip(f_j)<\infty$, then $\Lip(f)\leq L$. By \eqref{massY}, for $g=f$ and for each $g=f_j$,
\[
|S(h,g)-S(h_n,g)|\leq L\int_{\{|h|>n\}}|h|\,d\mu_S\to0.
\]
The estimate is uniform in $j$. Locality follows since $\{h_n\ne0\}\subseteq\{h\ne0\}$.
In particular, $aS\in\mathbf M_1(X)$ for every $a\in L_1(\mu_S)$.

For a Lipschitz map $F:X\to X'$ into another complete separable metric space, we write $F_\#\mu(B):=\mu(F^{-1}(B))$ and
\[
(F_\# S)(h,f):=S(h\circ F,f\circ F).
\]
It follows from \eqref{massY} that
\begin{equation}\label{pushmass}
\mu_{F_\#S}\leq\Lip(F)F_\#\mu_S.
\end{equation}
For a Lipschitz path $\theta:[s,r]\to X$ we use the push-forward of the oriented interval current \cite[Example~3.2]{AK},
\[
[\theta](h,f):=\int_s^r h(\theta(t))(f\circ\theta)'(t)\,dt.
\]
Only real-valued functions are differentiated here. By absolute continuity and \eqref{pushmass},
\begin{equation}\label{pathbd}
\partial[\theta]=e_{\theta(r),\theta(s)},\quad
\mu_{[\theta]}\leq\Lip(\theta)\theta_\#(dt|_{[s,r]}).
\end{equation}

We next compute the mass measure of $aS$ and estimate the norm of its boundary. For the assertion that $\partial(aS)\in\F(X)$, see \cite[Lemma~3.1]{Bate}.

\begin{lemma}\label{currentbd}
For every $S\in\mathbf M_1(X)$ and $a\in L_1(\mu_S)$,
\[
\mu_{aS}=|a|\mu_S,\quad Q_S(a)\in\F(X),\quad
\norm{Q_S(a)}\leq\mathbf M(aS)=\int_X |a|\,d\mu_S.
\]
\end{lemma}

\begin{proof}
By \eqref{massY}, $\mu_{aS}\leq|a|\mu_S$. In particular, for $b\in L_1(|a|\mu_S)$ the two successive weights satisfy
\[
(aS)(b,f)=S(ab,f).
\]
Indeed, approximate $b$ in $L_1(|a|\mu_S)$ by bounded Lipschitz functions. The measure inequality above ensures convergence on the left, and \eqref{massY} ensures convergence on the right. For every Borel set $A$ we have
\[
\mu_S\leq\mu_{1_AS}+\mu_{1_{X\setminus A}S}
\leq 1_A\mu_S+1_{X\setminus A}\mu_S=\mu_S.
\]
Thus $\mu_{1_AS}=1_A\mu_S$. For a simple function $a$ we apply this identity to $aS$ on each level set $A=\{a=c\}$. We obtain
\[
1_A\mu_{aS}=\mu_{1_A(aS)}=\mu_{c1_AS}=|c|1_A\mu_S.
\]
For general $a$ we choose simple functions $a_n\to a$ in $L_1(\mu_S)$. Then
\[
|\mu_{aS}-\mu_{a_nS}|(X)\leq\mathbf M((a-a_n)S)\leq\norm{a-a_n}_1\to0,
\]
which proves the mass formula.

We now consider the boundary. By \eqref{massY}, the functional $\ell=\partial S$ on $\Lipz(X)$ has norm at most $\mathbf M(S)$. Since $X$ is separable, the evaluations on a countable dense set span a dense subspace of $\F(X)$. Hence the weak$^*$ topology on the unit ball of $\Lipz(X)$ is metrizable. Since weak$^*$ convergence on this ball is pointwise convergence, the continuity axiom implies that $\ell$ is weak$^*$ continuous there.

Fix $\epsilon>0$. Choose a basic weak$^*$ neighborhood $U$ of zero such that $|\ell(f)|<\epsilon$ for every $f\in U$ with $\Lip(f)\leq1$. Let $V$ be the span of the finitely many vectors in $\F(X)$ defining $U$. Then
\[
\norm{\ell|_{V^\perp}}\leq\epsilon,\quad
V^\perp=\{f\in\Lipz(X):v(f)=0\ \text{for all }v\in V\}.
\]
Extend $\ell|_{V^\perp}$ by Hahn--Banach to a functional $\ell_0$ of norm at most $\epsilon$ on $\Lipz(X)$. Since $\ell-\ell_0$ vanishes on $V^\perp$ and $V$ is finite dimensional, $\ell-\ell_0\in V$. Thus $\operatorname{dist}(\ell,\F(X))\leq\epsilon$. The predual is norm closed, so $\partial S\in\F(X)$. Applying this result to $aS$ proves the lemma.
\end{proof}

\subsection{Existence of optimal currents}

We call $S\in\mathbf M_1(E)$ an \emph{optimal current} for $u\in\F(E)$ if
\[
\partial S=u,\quad \mathbf M(S)=\norm{u}.
\]
By Lemma~\ref{currentbd} this is the least possible mass for a current with boundary $u$. The quotient representation in \cite[Theorem~3.2]{Bate} and the results on geodesic spaces in \cite[Corollaries~5.2 and~5.3]{ARB} yield, in our setting,
\[
\norm{u}=\inf\{\mathbf M(S):S\in\mathbf M_1(E),\ \partial S=u\}.
\]
If $u$ is represented by a finite signed Borel measure of bounded support and total mass zero, attainment follows from \cite[Theorem~A.1]{PS}, since straight segments provide a Borel choice of geodesics. We shall prove that the infimum is attained for every $u\in\F(E)$ (Proposition~\ref{existscurrent}). We address uniqueness later, for vectors in a decomposition-closed copy of an $L_1$ space (Theorem~\ref{optimalY}).

A related minimum problem was studied by Bouchitt\'e, Champion and Jimenez~\cite[Theorem~3.6]{BCJ} on the closure of a bounded connected Lipschitz domain in Euclidean space, equipped with the intrinsic distance. They represented elements of the completion of the space of balanced measures in the Kantorovich norm as negative divergences of tangential vector measures of minimum total variation. We work with metric currents on a separable Banach space.

We recall how optimal transport yields norm-additive decompositions into two-point differences. Let $\nu$ be a finite signed Borel measure on $E$ such that
\[
\nu(E)=0,\quad \int_E \norm{x}\,d|\nu|(x)<\infty.
\]
The Bochner integral
\[
u_\nu:=\int_E\delta(x)\,d\nu(x)
\]
belongs to $\F(E)$, since $\delta$ is continuous, $\F(E)$ is separable and $\norm{\delta(x)}=\norm{x}$ (see \cite[Chapter~II]{DU}). Let $m:=\nu^+(E)=\nu^-(E)$. If $m>0$, we apply \cite[Theorem~4.1 and Particular Case~5.16]{Villani} to the probabilities $\nu^+/m$ and $\nu^-/m$ on the complete separable space $E$. Multiplying an optimal plan by $m$, we obtain a measure $\pi$ with marginals $\nu^+$ and $\nu^-$ such that
\begin{equation}\label{planY}
u_\nu=\int_{E\times E} e_{x,y}\,d\pi(x,y),\quad
\norm{u_\nu}=\int_{E\times E}\norm{x-y}\,d\pi(x,y).
\end{equation}
Indeed, the first identity follows from the marginals and the second from the dual formula
\[
\norm{u_\nu}=\sup_{\Lip(f)\leq1}\int_E f\,d\nu.
\]
For $m=0$ we take $\pi=0$. In particular, every finite linear combination of evaluations admits a finite decomposition of the form \eqref{planY}. We first add a coefficient at $0$ to make the sum of the coefficients zero, which leaves the vector unchanged since $\delta(0)=0$.

For finitely supported vectors we join each pair in \eqref{planY} by a segment. We first pass to the limit on a compact convex set, where pointwise convergence of uniformly Lipschitz functions implies uniform convergence.

\begin{lemma}\label{compactcurrent}
Let $P\subseteq E$ be compact and convex with $0\in P$. For every $u\in\F(P)$ there exists $S\in\mathbf M_1(P)$ such that
\[
\partial S=u,\quad \mathbf M(S)=\norm{u}.
\]
\end{lemma}

\begin{proof}
Choose finite linear combinations $u_n$ of evaluations on $P$ with $u_n\to u$ in $\F(P)$. By \eqref{planY} and the isometric embedding $\F(P)\subseteq\F(E)$, we can write
\[
u_n=\sum_{j=1}^{k_n}c_{nj}e_{x_{nj},y_{nj}},\quad
\norm{u_n}=\sum_{j=1}^{k_n}c_{nj}\norm{x_{nj}-y_{nj}},
\]
where $c_{nj}>0$ and $x_{nj},y_{nj}\in P$. Let
\[
\theta_{nj}(t):=(1-t)y_{nj}+t x_{nj}\quad(0\leq t\leq1),\quad
S_n:=\sum_{j=1}^{k_n}c_{nj}[\theta_{nj}].
\]
By convexity these paths lie in $P$. Combining \eqref{pathbd} with Lemma~\ref{currentbd}, we obtain
\[
\partial S_n=u_n,\quad
\norm{u_n}\leq\mathbf M(S_n)\leq\sum_{j=1}^{k_n}c_{nj}\norm{x_{nj}-y_{nj}}=\norm{u_n}.
\]

Let $M:=\sup_n\norm{u_n}<\infty$. By \eqref{massY}, for every $h,f\in\Lip(P)$ we have
\[
|S_n(h,f)|\leq M\norm{h}_\infty\Lip(f),\quad \mu_{S_n}(P)\leq M.
\]
Thus for each pair $(h,f)$ the values $S_n(h,f)$ lie in a compact interval. By the Banach--Alaoglu theorem the measures lie in a weak$^*$ compact ball of $C(P)^*$. Fix a free ultrafilter $\mathcal U$ on $\mathbb N$. Every sequence in a compact Hausdorff space has a unique limit along $\mathcal U$, which agrees with the ordinary limit whenever the latter exists. We can therefore use the same $\mathcal U$ for all test pairs and for the measures. Set
\[
S(h,f):=\lim_{\mathcal U}S_n(h,f),\quad
\mu:=\lim_{\mathcal U}\mu_{S_n},
\]
where the second limit is taken in the weak$^*$ topology of $C(P)^*$. Then $\mu\geq0$ and $\mu(P)=\lim_n\norm{u_n}=\norm{u}$. Bilinearity and locality pass to the limit. We also obtain
\[
S(1,f)=u(f),\quad |S(h,f)|\leq\Lip(f)\int_P |h|\,d\mu.
\]

It remains to verify continuity in $f$. Applying \eqref{prodY} to each $S_n$ and then taking the same ultrafilter limit, we obtain
\[
S(h,f)=\lim_{\mathcal U}\bigl(u_n(hf)-S_n(f,h)\bigr)=u(hf)-S(f,h).
\]
Suppose $f_j\to0$ pointwise on $P$ and $\sup_j\Lip(f_j)<\infty$. Compactness implies $\norm{f_j}_\infty\to0$. For fixed $h\in\Lip(P)$,
\[
\Lip(hf_j)\leq\norm{h}_\infty\Lip(f_j)+\norm{f_j}_\infty\Lip(h).
\]
Thus $u(hf_j)\to0$ by \eqref{weakY}, while
\[
|S(f_j,h)|\leq\norm{f_j}_\infty\Lip(h)\mu(P)\to0.
\]
Hence $S(h,f_j)\to0$. This proves continuity without any uniform estimate on the total variations of the measures representing $u_n$. We now have $S\in\mathbf M_1(P)$, and Lemma~\ref{currentbd} implies
\[
\norm{u}\leq\mathbf M(S)\leq\mu(P)=\norm{u}.
\]
\end{proof}

A norm-additive decomposition into compactly supported vectors allows us to remove the compactness assumption.

\begin{proposition}\label{existscurrent}
Let $E$ be a separable real Banach space. Every $u\in\F(E)$ has an optimal current.
\end{proposition}

\begin{proof}
By \cite[Theorem~2.1]{APS} there are compact sets $K_j\subseteq E$ containing $0$ and vectors $u_j\in\F(K_j)$ such that
\[
u=\sum_{j=1}^\infty u_j,\quad \norm{u}=\sum_{j=1}^\infty\norm{u_j}.
\]
Here we take $K_j=\supp u_j\cup\{0\}$, using the definition of support in \cite[Section~1]{APS}. The set $P_j=\overline{\operatorname{conv}}K_j$ is compact. Indeed, for each $\epsilon>0$ a finite $\epsilon$-net $N\subseteq K_j$ satisfies
\[
P_j\subseteq\operatorname{conv}N+\epsilon B_E.
\]
Since $\operatorname{conv}N$ is compact, $P_j$ is totally bounded and complete.

Applying Lemma~\ref{compactcurrent} in $P_j$ and pushing the current forward by the inclusion into $E$, we obtain $S_j\in\mathbf M_1(E)$ with
\[
\partial S_j=u_j,\quad \mathbf M(S_j)\leq\norm{u_j}
\]
by \eqref{pushmass}. Thus $S=\sum_j S_j$ converges absolutely in the mass norm. By Lemma~\ref{currentbd},
\[
\partial S=\sum_j u_j=u,\quad
\norm{u}\leq\mathbf M(S)\leq\sum_j\norm{u_j}=\norm{u}.
\]
\end{proof}

\subsection{Two-point differences in a decomposition-closed subspace}

We first extend the defining property of a decomposition-closed subspace from finite sums to Bochner integrals.

\begin{lemma}\label{integralY}
Let $Y\subseteq\F(E)$ be decomposition-closed, and let $\omega\mapsto u_\omega$ be a Bochner integrable function from a measure space $(\Omega,\Sigma,\eta)$ into $\F(E)$. If
\[
u=\int_\Omega u_\omega\,d\eta(\omega)\in Y,\quad
\norm{u}=\int_\Omega\norm{u_\omega}\,d\eta(\omega),
\]
then
\[
u_\omega\in Y\quad\text{for }\eta\text{-almost every }\omega.
\]
\end{lemma}

\begin{proof}
For $B\in\Sigma$ let
\[
v_B:=\int_B u_\omega\,d\eta(\omega).
\]
Since
\[
\norm{u}\leq\norm{v_B}+\norm{u-v_B}
\leq\int_\Omega\norm{u_\omega}\,d\eta(\omega)=\norm{u},
\]
we have $v_B\in I(u)\subseteq Y$. Let $q:\F(E)\to\F(E)/Y$ be the quotient map. Then
\[
\int_B q(u_\omega)\,d\eta(\omega)=q(v_B)=0\quad(B\in\Sigma).
\]
Since $\F(E)/Y$ is separable, its dual unit ball contains a countable weak$^*$ dense set $\{\ell_n:n\geq1\}$. Applying $\ell_n$ under the integral, we obtain $\ell_n(q(u_\omega))=0$ almost everywhere for each $n$. Off a single null set,
\[
\norm{q(u_\omega)}=\sup_n|\ell_n(q(u_\omega))|=0.
\]
Thus $u_\omega\in Y$ almost everywhere.
\end{proof}

For the rest of Section~\ref{S2}, let $Y\subseteq\F(E)$ be a decomposition-closed subspace linearly isometric to an $L_1$ space. We shall prove that every $u\in Y$ has a unique optimal current. The difference of two optimal currents for the same $u$ is closed. To show that this difference vanishes, we first determine which pairs $x,y\in E$ satisfy $e_{x,y}\in Y$.

Define a relation on $E$ by
\begin{equation}\label{relY}
x\sim y\quad\Longleftrightarrow\quad e_{x,y}\in Y.
\end{equation}
This is an equivalence relation since $e_{y,x}=-e_{x,y}$ and $e_{x,z}=e_{x,y}+e_{y,z}$. The next lemma describes the classes and the norm on the sum of their free spaces.

\begin{lemma}\label{classesY}
Each class in \eqref{relY} is closed and convex. There are at most countably many nonsingleton classes, each contained in an affine line. For distinct classes $C_1,\ldots,C_m$ and $w_i\in D(C_i)$,
\begin{equation}\label{sumY}
\norm{\sum_{i=1}^m w_i}=\sum_{i=1}^m\norm{w_i}.
\end{equation}
\end{lemma}

\begin{proof}
Each class is closed by continuity of $\delta$ and closedness of $Y$. For $x\sim y$ and $z=(1-t)x+ty$ with $0\leq t\leq1$,
\[
\norm{e_{x,z}}+\norm{e_{z,y}}=\norm{x-y}=\norm{e_{x,y}}.
\]
Thus $e_{x,z}\in I(e_{x,y})\subseteq Y$, proving convexity. For each class $C$ we have
\[
\F(C)\cong D(C)\subseteq Y
\]
isometrically, with any point of $C$ as base point. By \cite[Theorem~4.2]{Godard}, $C$ embeds isometrically into an $\R$-tree. If $x,y,z\in C$ were affinely noncollinear, the segment from $x$ to $y$ and the broken line from $x$ through $z$ to $y$ would be two distinct simple arcs in $C$ with the same endpoints. This contradicts uniqueness of arcs in an $\R$-tree.

To prove \eqref{sumY}, first suppose each $w_i$ is a finite sum of scalar multiples of differences in $C_i$. Choose a finitely supported signed measure $\nu_i$ on $C_i$ of total mass zero such that $w_i=u_{\nu_i}$. Apply \eqref{planY} to $\nu=\sum_i\nu_i$. Since $u_\nu=\sum_i w_i\in Y$, Lemma~\ref{integralY} implies
\[
e_{x,y}\in Y\quad\text{for }\pi\text{-almost every }(x,y).
\]
The marginals of $\pi$ are concentrated on $\bigcup_i C_i$. Hence $\pi$ is concentrated on $\bigcup_i(C_i\times C_i)$. By disjointness, $\pi_i=\pi|_{C_i\times C_i}$ has marginals $\nu_i^+$ and $\nu_i^-$. Consequently,
\[
\sum_i\norm{w_i}\leq\sum_i\int_{C_i\times C_i}\norm{x-y}\,d\pi_i(x,y)
=\norm{\sum_i w_i}.
\]
The triangle inequality proves equality, and approximation in each $D(C_i)$ proves \eqref{sumY} in general.

For every nonsingleton class $C$ choose a unit vector $w_C\in D(C)$. By \eqref{sumY}, $\norm{w_C-w_{C'}}=2$ whenever $C\ne C'$. Since $\F(E)$ is separable, there are at most countably many such classes.
\end{proof}

\subsection{Closed currents and uniqueness}

Let $(C_i)_{i\in J}$ be the family of nonsingleton classes in Lemma~\ref{classesY}, and let
\[
A:=\bigcup_{i\in J}C_i.
\]
This is a Borel set. We first show that certain closed currents are concentrated on $A$. We shall then use \eqref{sumY} to prove that the restriction to each $C_i$ is itself closed.

\begin{lemma}\label{concentrateY}
Let $W\in\mathbf M_1(E)$. Suppose that for every Lipschitz function $b$ with bounded support we have
\begin{equation}\label{cycleY}
\partial W=0,\quad Q_W(b)\in Y.
\end{equation}
Then $\mu_W(E\setminus A)=0$.
\end{lemma}

\begin{proof}
Fix a Lipschitz function $b$ with bounded support. The formula
\[
\nu_b(B):=-W(1_B,b)\quad(B\subseteq E\text{ Borel})
\]
defines a signed measure, since $W(\cdot,b)$ is continuous on $L_1(\mu_W)$. We have
\[
|\nu_b|\leq\Lip(b)\mu_W,\quad
\nu_b(E)=-\partial W(b)=0.
\]
By \eqref{localY}, $\nu_b$ is concentrated on $\supp b$. For $f\in\Lip_b(E)$, the product rule \eqref{prodY} and $\partial W=0$ imply
\[
Q_W(b)(f)=W(b,f)=-W(f,b)=\int_E f\,d\nu_b.
\]
For arbitrary $f\in\Lip(E)$, take $f_n=\max\{-n,\min\{f,n\}\}$. These functions converge pointwise to $f$ with $\Lip(f_n)\leq\Lip(f)$, and $f_n=f$ on $\supp b$ for all sufficiently large $n$. Thus
\[
Q_W(b)(f)=\lim_n W(b,f_n)=\lim_n\int_E f_n\,d\nu_b=\int_E f\,d\nu_b.
\]
This argument requires no integrability of $f$ with respect to $\mu_W$.

Since $\nu_b$ has bounded support, we may apply \eqref{planY} to $u_{\nu_b}=Q_W(b)\in Y$. For the resulting plan $\pi$, Lemma~\ref{integralY} implies $x\sim y$ for $\pi$-almost every $(x,y)$. Since $\nu_b^+\perp\nu_b^-$, we can choose a Borel set $D\subseteq E$ with
\[
\nu_b^+(E\setminus D)=\nu_b^-(D)=0.
\]
Thus $\pi$ is concentrated on $D\times(E\setminus D)$. For $\pi$-almost every $(x,y)$, the points $x$ and $y$ are distinct and lie in the same class. Hence $\pi$ is concentrated on the countable union
\[
\bigcup_{i\in J}(C_i\times C_i)\subseteq A\times A.
\]
Both marginals are therefore concentrated on $A$, so
\[
|\nu_b|(E\setminus A)=0.
\]

Let $P:=1_{E\setminus A}W$. For every $h\in\Lip_b(E)$ and every Lipschitz $b$ with bounded support,
\[
P(h,b)=-\int_{E\setminus A}h\,d\nu_b=0.
\]
To extend this identity to $f\in\Lip(E)$, let
\[
\chi_n(x):=\min\Bigl\{1,\Bigl(2-\frac{\norm{x}}{n}\Bigr)_+\Bigr\},\quad
b_n:=\chi_n(f-f(0)).
\]
Then $b_n$ vanishes outside the ball of radius $2n$ and $\Lip(b_n)\leq3\Lip(f)$. Indeed, for $\norm{x}\leq2n$ and arbitrary $y$,
\[
|b_n(x)-b_n(y)|\leq
|f(x)-f(0)|\,|\chi_n(x)-\chi_n(y)|+|f(x)-f(y)|
\leq3\Lip(f)\norm{x-y}.
\]
As $b_n\to f-f(0)$ pointwise, continuity and locality imply $P(h,f)=\lim_n P(h,b_n)=0$. Thus $P=0$, and Lemma~\ref{currentbd} yields $\mu_W(E\setminus A)=0$.
\end{proof}

We next show that a line cannot carry a nonzero closed current.

\begin{lemma}\label{closedlineY}
If $P\in\mathbf M_1(E)$ is closed and concentrated on an affine line $\Gamma$, then $P=0$.
\end{lemma}

\begin{proof}
Choose a unit-speed parametrization $\gamma:\R\to\Gamma$ and extend $\gamma^{-1}$ to a $1$-Lipschitz function $\psi:E\to\R$. Then
\[
Z:=\psi_\#P,\quad \partial Z=0,\quad \gamma_\#Z=P.
\]
Indeed, $\partial Z(f)=\partial P(f\circ\psi)=0$. For the last identity, let $F:=\gamma\circ\psi$. Since $F(x)=x$ for $x\in\Gamma$, we have
\[
(\gamma_\#Z)(h,f)=P(h\circ F,f\circ F)
=P(1_\Gamma h,f\circ F)=P(1_\Gamma h,f)=P(h,f).
\]
Here we used \eqref{massY} in the first variable and \eqref{localY} for $f\circ F-f$ in the second.

By the one-dimensional case of \cite[Theorem~3.8]{AK}, every metric $1$-current of finite mass on $\R$ has a mass measure absolutely continuous with respect to Lebesgue measure. In particular, there is a $g\in L_1(\R)$ such that
\[
Z(h,f)=\int_\R h(t)g(t)f'(t)\,dt.
\]
The function
\[
F_0(t):=\int_0^t\operatorname{sgn}g(s)\,ds
\]
is $1$-Lipschitz. Since $Z$ is closed,
\[
0=\partial Z(F_0)=\int_\R |g(t)|\,dt.
\]
Thus $Z=0$, whence $P=\gamma_\#Z=0$.
\end{proof}

To prove that $W$ vanishes under the hypotheses of Lemma~\ref{concentrateY}, it remains to show that each restriction $1_{C_i}W$ is closed.

\begin{lemma}\label{killcycle}
If $W\in\mathbf M_1(E)$ satisfies \eqref{cycleY} for every Lipschitz function $b$ with bounded support, then $W=0$.
\end{lemma}

\begin{proof}
By Lemmas~\ref{concentrateY} and~\ref{currentbd},
\[
W=\sum_{i\in J}W_i,\quad W_i:=1_{C_i}W,\quad
\sum_{i\in J}\mathbf M(W_i)=\mu_W(A)=\mathbf M(W).
\]
The series converges in mass, since the mass of the remainder equals the measure of the remaining classes. If $f$ is constant on $C_i$, then $\partial W_i(f)=W(1_{C_i},f)=0$ by \eqref{localY}. Thus \eqref{annY} and Lemma~\ref{currentbd} imply
\[
\partial W_i\in D(C_i),\quad
\sum_{i\in J}\partial W_i=\partial W=0
\]
with absolute convergence. Applying \eqref{sumY} to finite partial sums and passing to the limit, we obtain
\[
\sum_{i\in J}\norm{\partial W_i}=\norm{\partial W}=0.
\]
Each $W_i$ is therefore closed. Since each $C_i$ lies in a line, Lemma~\ref{closedlineY} implies $W_i=0$ for every $i$.
\end{proof}

We apply Lemma~\ref{killcycle} first to the difference of two optimal currents and then to a linear combination with zero boundary.

\begin{theorem}\label{optimalY}
Let $E$ be a separable real Banach space and let $Y\subseteq\F(E)$ be a decomposition-closed subspace linearly isometric to an $L_1$ space. Every $u\in Y$ has a unique optimal current $R_Yu$. The map
\[
R_Y:Y\to\mathbf M_1(E)
\]
is a linear isometry. For $S=R_Yu$ and every $a\in L_1(\mu_S)$,
\[
Q_S(a)\in H(u)\subseteq Y,\quad
R_YQ_S(a)=aS,\quad
\norm{Q_S(a)}=\int_E|a|\,d\mu_S.
\]
\end{theorem}

\begin{proof}
Fix $u\in Y$ and choose any optimal current $S$ for $u$ by Proposition~\ref{existscurrent}. For $0\leq a\leq1$, Lemma~\ref{currentbd} implies
\[
\norm{u}\leq\norm{Q_S(a)}+\norm{Q_S(1-a)}
\leq\mathbf M(aS)+\mathbf M((1-a)S)=\mathbf M(S)=\norm{u}.
\]
Equality throughout implies
\begin{equation}\label{partY}
Q_S(a)\in I(u),\quad \norm{Q_S(a)}=\mathbf M(aS)\quad(0\leq a\leq1).
\end{equation}
In particular $Q_S(1_B)\in I(u)$ for every Borel set $B$. By linearity of $Q_S$ and approximation by simple functions in $L_1(\mu_S)$,
\begin{equation}\label{weightsY}
Q_S(a)\in H(u)\subseteq Y\quad(a\in L_1(\mu_S)).
\end{equation}

If $S'$ is another optimal current for $u$, then $\partial(S-S')=0$. For every Lipschitz function $b$ with bounded support, \eqref{weightsY} implies
\[
Q_{S-S'}(b)=Q_S(b)-Q_{S'}(b)\in Y.
\]
By Lemma~\ref{killcycle}, $S=S'$. Define $R_Yu:=S$. For $u,v\in Y$ and $s,t\in\R$, let
\[
W:=R_Y(su+tv)-sR_Yu-tR_Yv.
\]
We have $\partial W=0$, and \eqref{weightsY} applied to each of the three optimal currents implies $Q_W(b)\in Y$ for every such $b$. Lemma~\ref{killcycle} again yields $W=0$. Thus $R_Y$ is linear, and $\mathbf M(R_Yu)=\norm{u}$ by optimality.

Finally, for $0\leq a\leq1$, \eqref{partY} shows that $aS$ is optimal for $Q_S(a)$. Uniqueness implies $R_YQ_S(a)=aS$. By linearity this holds for all simple $a$. Both sides depend continuously on $a$ in $L_1(\mu_S)$ by Lemma~\ref{currentbd} and the isometry of $R_Y$. Hence for every $a\in L_1(\mu_S)$ we have $R_YQ_S(a)=aS$ and
\[
\norm{Q_S(a)}=\mathbf M(aS)=\int_E|a|\,d\mu_S.
\]
\end{proof}

\section{Rectifiable currents and Jordan curves}\label{S3}

We use the path decomposition of closed currents twice. First we prove that the optimal currents in Theorem~\ref{optimalY} are rectifiable. We then use the same decomposition to show how a condition on the weights of a closed rectifiable current singles out multiples of currents of oriented Jordan curves.

Throughout this section $E$ is a separable real Banach space and $\HH^1$ denotes one-dimensional Hausdorff measure for the norm metric. For every Borel set $D\subseteq\R$, let $\lambda_D:=dt|_D$.

\subsection{Decomposition of closed currents into paths}

We call $S\in\mathbf M_1(E)$ \emph{rectifiable} if there is a finite or countable family of Lipschitz paths $\gamma_j:I_j\to E$ on compact intervals such that
\[
\mu_S\ll\HH^1,
\quad
\mu_S\Bigl(E\setminus\bigcup_j\gamma_j(I_j)\Bigr)=0.
\]
This agrees with the one-dimensional definition in \cite[Section~4]{AK}, since a Lipschitz map on a compact subset of $\R$ extends to the intervening intervals by affine interpolation.

For a Lipschitz path $\theta:I\to E$ on a compact interval, its metric speed
\[
\operatorname{md}\theta(t):=
\lim_{s\to t}\frac{\norm{\theta(s)-\theta(t)}}{|s-t|}
\]
exists almost everywhere. Extending $\theta$ constantly beyond the endpoints, we obtain from the metric area formula \cite[Theorem~2 and Corollary~8]{Kirchheim}
\begin{equation}\label{areacurve}
\int_{\theta^{-1}(D)}\operatorname{md}\theta(t)\,dt
=\int_D\#\{t\in I:\theta(t)=x\}\,d\HH^1(x)
\end{equation}
for every Borel set $D\subseteq E$, where we count preimages only in $I$. For each $f\in\Lip(E)$ we have
\[
|(f\circ\theta)'|\leq \Lip(f)\operatorname{md}\theta
\quad\text{almost everywhere on }I.
\]
Thus the definition of $[\theta]$ yields
\begin{equation}\label{speedmass}
\mu_{[\theta]}\leq \theta_\#\bigl((\operatorname{md}\theta)\lambda_I\bigr).
\end{equation}
We first need a decomposition in which the paths have a prescribed length $L>0$. We equip the space
\[
\mathcal P_L(E):=\{\theta:[0,L]\to E:\Lip(\theta)\leq 1\}
\]
with the uniform metric.

\begin{lemma}\label{pathsclosed}
Let $N\in\mathbf M_1(E)$ satisfy $\partial N=0$ and let $L>0$. There is a finite positive Borel measure $\eta$ on $\mathcal P_L(E)$ such that
\begin{equation}\label{closedaverage}
\begin{split}
N(h,f)=&\int [\theta](h,f)\,d\eta(\theta),\\
\mu_N=&\int\theta_\#\lambda_{[0,L]}\,d\eta(\theta),
\quad
\eta(\mathcal P_L(E))=\frac{\mathbf M(N)}{L}.
\end{split}
\end{equation}
The first equality holds for every bounded Borel function $h$ and every $f\in\Lip(E)$. For $\eta$-almost every $\theta$, we have $\operatorname{md}\theta=1$ almost everywhere and, simultaneously for all $0\leq s<r\leq L$,
\begin{equation}\label{closedparts}
\mu_{[\theta|_{[s,r]}]}=\theta_\#\lambda_{[s,r]},
\quad
\mathbf M([\theta|_{[s,r]}])=r-s.
\end{equation}
\end{lemma}

\begin{proof}
We apply \cite[Theorem~3.1 and Corollary~4.1]{PSZ} to $N$ with the metric $d/L$, where $d$ is the norm metric. This change multiplies the Lipschitz constants of real-valued test functions on $E$ by $L$ and divides the mass measure of every one-dimensional current by $L$. In the new metric, the theorem represents $N$ on Lipschitz tests by paths of length and mass one. In the proof of the corollary the authors parametrize these paths at constant speed on $[0,1]$, with a Borel measure of total mass $\mathbf M(N)/L$. Returning to $d$, we send each such path $\widetilde\theta$ to
\[
\theta(t):=\widetilde\theta\Bigl(\frac{t}{L}\Bigr)
\quad(0\leq t\leq L).
\]
Substitution shows that this change of parameter preserves the path current. The map $\widetilde\theta\mapsto\theta$ is continuous for the uniform metrics. The image measure $\eta$ is carried by $\mathcal P_L(E)$ and satisfies the first equality of \eqref{closedaverage} for Lipschitz tests. Moreover,
\[
\mathbf M([\theta])=L
\quad\text{for }\eta\text{-almost every }\theta.
\]

To pass to Borel functions, fix $f\in\Lip(E)$ and extend each $\theta$ constantly beyond $L$. A jointly Borel version of $(f\circ\theta)'(t)$ is
\[
v_f(\theta,t):=\limsup_{n\to\infty}
n\left((f\circ\theta)\left(t+\frac{1}{n}\right)-(f\circ\theta)(t)\right),
\]
since evaluation is continuous. For each path this formula agrees with the derivative almost everywhere and $|v_f|\leq\Lip(f)$. Hence
\[
[\theta](h,f)=\int_0^L h(\theta(t))v_f(\theta,t)\,dt
\]
is Borel in $\theta$ for bounded Borel $h$. For each fixed $\theta$ the formula agrees with the extension of the first variable defined in Section~\ref{S2}. Indeed, approximate $h$ in $L_1(\theta_\#\lambda_{[0,L]})$ by bounded Lipschitz functions and use $\mu_{[\theta]}\leq\theta_\#\lambda_{[0,L]}$ from \eqref{pathbd}.

Let
\[
\operatorname{ev}(\theta,t):=\theta(t),\quad
\tau:=\operatorname{ev}_\#(\eta\otimes\lambda_{[0,L]})
=\int\theta_\#\lambda_{[0,L]}\,d\eta(\theta).
\]
For every bounded Borel function $h$, \eqref{massY} and the preceding integral formula yield
\begin{align*}
|N(h,f)|\leq&\Lip(f)\int_E|h|\,d\mu_N,\\
\left|\int[\theta](h,f)\,d\eta(\theta)\right|
\leq&\Lip(f)\int_E|h|\,d\tau.
\end{align*}
Both sides of the first equality in \eqref{closedaverage} are therefore continuous in $h$ for the $L_1(\mu_N+\tau)$ norm. They agree on $\Lip_b(E)$ and hence, by density, on all bounded Borel functions. The second estimate now implies $\mu_N\leq\tau$. Equality follows from
\[
\tau(E)=L\eta(\mathcal P_L(E))=\mathbf M(N).
\]

For every path with $\mathbf M([\theta])=L$, \eqref{speedmass} implies
\[
L\leq\int_0^L\operatorname{md}\theta(t)\,dt\leq L.
\]
Hence $\operatorname{md}\theta=1$ almost everywhere. Fix such a path. For arbitrary $0\leq s<r\leq L$, we split it at $s$ and $r$ and obtain
\[
L\leq s+\mathbf M([\theta|_{[s,r]}])+L-r\leq L.
\]
The measures in \eqref{pathbd} on $[s,r]$ have the same total mass and hence are equal. Thus \eqref{closedparts} holds for all subintervals of the same path.
\end{proof}

\subsection{Rectifiability of the currents \texorpdfstring{$R_Yu$}{R(Y)u}}

To apply Lemma~\ref{pathsclosed} to an arbitrary current, we first complete it to a closed current in one more dimension. We then restrict the resulting path currents to the original hyperplane. This method occurs in \cite[Lemma~4.3, Corollary~5.1 and Section~7.2]{ARB} and \cite[proof of Theorem~6.3]{Bate}. Here we carry out the construction directly in the maximum norm. We need only finite mass for the added current.

\begin{lemma}\label{piecescurrent}
For each $S\in\mathbf M_1(E)$ there are a finite measure space $(\Omega,\eta)$, rectifiable currents $C_\theta\in\mathbf M_1(E)$ and a nonnegative $m\in L_1(\eta)$ such that
\begin{equation}\label{piecesaverage}
S(h,f)=\int_\Omega C_\theta(h,f)\,d\eta(\theta),
\quad
\mathbf M(C_\theta)\leq m(\theta),
\quad
\int_\Omega m\,d\eta=\mathbf M(S).
\end{equation}
For every bounded Lipschitz $h$ and every $f\in\Lip(E)$, the function $\theta\mapsto C_\theta(h,f)$ is measurable.
\end{lemma}

\begin{proof}
Let $u:=\partial S\in\F(E)$ by Lemma~\ref{currentbd}. We first construct a current with the same boundary as the image of $S$ under the inclusion
\[
i:E\to Z:=E\oplus_\infty\R,
\quad i(x):=(x,0),
\quad \norm{(x,t)}_Z:=\max\{\norm{x},|t|\}.
\]
Let $H:=i(E)$ and let $p:Z\to E$ be the projection $p(x,t):=x$. We choose finitely supported $w_k\in\F(E)$ with $w_0=0$ and $\norm{u-w_k}\leq 2^{-k}$ for $k\geq1$. Then
\[
\sum_{k\geq1}\norm{w_k-w_{k-1}}
\leq \norm{w_1}+\sum_{k\geq2}(2^{-k}+2^{1-k})<\infty.
\]
Representing each difference by a finite signed measure of total mass zero, with a compensating atom at $0$ if needed, we apply \eqref{planY} to each of these measures. Enumerating the terms in the resulting finite sums, we obtain
\[
u=\sum_n c_n e_{x_n,y_n},
\quad d_n:=\norm{x_n-y_n}>0,
\quad \sum_n|c_n|d_n=\sum_{k\geq1}\norm{w_k-w_{k-1}}.
\]
For each $n$ let $\sigma_n$ traverse the two line segments
\[
i(y_n)\longrightarrow
\left(\frac{x_n+y_n}{2},\frac{d_n}{2}\right)
\longrightarrow i(x_n)
\]
at unit speed. Both segments have length $d_n/2$, and $\sigma_n$ meets $H$ only at its endpoints. By \eqref{pathbd} the series
\[
V:=\sum_n c_n[\sigma_n]
\]
converges in mass, with $\mathbf M(V)\leq\sum_n|c_n|d_n$ and $\mu_V(H)=0$. For $f\in\Lip(Z)$, continuity of the boundary map in Lemma~\ref{currentbd} yields
\[
V(1,f)=\sum_n c_n\bigl(f(i(x_n))-f(i(y_n))\bigr)
=S(1,f\circ i).
\]
Since $\mu_{i_\#S}$ is concentrated on $H$ by \eqref{pushmass}, the current $N:=i_\#S-V$ satisfies
\[
\partial N=0,\quad 1_HN=i_\#S,\quad
\mu_N(H)=\mathbf M(i_\#S)=\mathbf M(S).
\]
Here we used Lemma~\ref{currentbd} for the weight $1_H$. The last equality follows from \eqref{pushmass} applied to $i$ and $p$, since both are $1$-Lipschitz and $p\circ i=\id_E$.

We now apply Lemma~\ref{pathsclosed} in $Z$ with $L=1$. On $\Omega:=\mathcal P_1(Z)$ with the measure $\eta$ from that lemma, let
\[
C_\theta:=p_\#(1_H[\theta]),
\quad
m(\theta):=\int_0^1 1_H(\theta(t))\,dt.
\]
By \eqref{closedaverage}, $m$ is measurable with $\int_\Omega m\,d\eta=\mu_N(H)$. For each test pair $(h,f)$ on $E$ we have
\[
C_\theta(h,f)=[\theta](1_H(h\circ p),f\circ p).
\]
The Borel extension in Lemma~\ref{pathsclosed} proves measurability and yields
\[
\int_\Omega C_\theta(h,f)\,d\eta(\theta)
=N(1_H(h\circ p),f\circ p)=S(h,f).
\]
Finally, for $\gamma:=p\circ\theta$, the estimate $|(f\circ\gamma)'|\leq\Lip(f)\operatorname{md}\gamma$ implies
\[
\mu_{C_\theta}(D)\leq
\int_0^1 1_H(\theta(t))1_D(\gamma(t))\operatorname{md}\gamma(t)\,dt
\]
for every Borel set $D\subseteq E$. Since $\operatorname{md}\gamma\leq1$ almost everywhere, $\mathbf M(C_\theta)\leq m(\theta)$. Moreover, $\mu_{C_\theta}$ is concentrated on $\gamma([0,1])$ and vanishes on $\HH^1$-null sets by \eqref{areacurve}. Thus each $C_\theta$ is rectifiable.
\end{proof}

To prove that $R_Yu$ is rectifiable, we take the Bochner integral of the boundaries $\partial C_\theta$ in \eqref{piecesaverage}. We then use uniqueness to show that $C_\theta=R_Y(\partial C_\theta)$ almost everywhere. This argument does not require strong measurability of $\theta\mapsto C_\theta$ in the mass norm.

\begin{lemma}\label{rectY}
Let $E$ be a separable real Banach space and let $Y\subseteq\F(E)$ be a decomposition-closed subspace linearly isometric to an $L_1$ space. Then
\[
R_Yu\text{ is rectifiable for every }u\in Y.
\]
\end{lemma}

\begin{proof}
Fix $u\in Y$. We apply Lemma~\ref{piecescurrent} to $S:=R_Yu$ and let $u_\theta:=\partial C_\theta$. By Lemma~\ref{currentbd},
\[
u_\theta\in\F(E),
\quad \norm{u_\theta}\leq\mathbf M(C_\theta)\leq m(\theta).
\]
For every $f\in\Lipz(E)$, the scalar function $\theta\mapsto\langle f,u_\theta\rangle=C_\theta(1,f)$ is measurable. Since $\F(E)$ is separable, the Pettis measurability theorem \cite[Chapter~II]{DU} implies strong measurability. The estimate above implies Bochner integrability. Taking $h=1$ in \eqref{piecesaverage} and using optimality, we obtain
\[
u=\int_\Omega u_\theta\,d\eta(\theta),
\quad
\norm{u}\leq\int_\Omega\norm{u_\theta}\,d\eta(\theta)
\leq\int_\Omega m\,d\eta=\mathbf M(S)=\norm{u}.
\]
By Lemma~\ref{integralY}, $u_\theta\in Y$ almost everywhere. The nonnegative measurable function $\theta\mapsto m(\theta)-\norm{u_\theta}$ has integral zero. Thus for almost every $\theta$ we have
\[
u_\theta\in Y,\quad
\norm{u_\theta}\leq\mathbf M(C_\theta)\leq m(\theta)=\norm{u_\theta}.
\]
For each such $\theta$, uniqueness in Theorem~\ref{optimalY} implies $C_\theta=R_Yu_\theta$.

Rectifiable currents form a closed linear subspace in the mass norm. Indeed, $\mu_{aP+bQ}\leq |a|\mu_P+|b|\mu_Q$ proves linearity. If $P_n$ are rectifiable and $\mathbf M(P-P_n)\to0$, take the union $B$ of the countably many path images carrying the measures $\mu_{P_n}$. For $D=E\setminus B$ or any $\HH^1$-null Borel set $D$,
\[
\mu_P(D)\leq\mu_{P_n}(D)+\mathbf M(P-P_n)\to0.
\]
By linearity and continuity of $R_Y$ in Theorem~\ref{optimalY}, the set
\[
Z_Y:=\{w\in Y:R_Yw\text{ is rectifiable}\}
\]
is a closed linear subspace of $Y$. Since $u_\theta\in Z_Y$ almost everywhere, its Bochner integral $u$ belongs to $Z_Y$ as well.
\end{proof}

\subsection{Comparison of rectifiable currents}

We next compare two rectifiable currents in the same one-dimensional coordinates. We shall use part~(i) to prove that the mass measures associated with different sides of a triangle are mutually singular. Part~(ii) will allow us to express the current of a closed subpath as a weighted current.

\begin{lemma}\label{compare}
Let $P,Q\in\mathbf M_1(E)$ be rectifiable.
\begin{enumerate}[\normalfont(i)]
\item If
\[
\mathbf M(P+Q)=\mathbf M(P-Q)=\mathbf M(P)+\mathbf M(Q),
\]
then $\mu_P\perp\mu_Q$.
\item If $\mu_Q\ll\mu_P$, then there is an $a\in L_1(\mu_P)$ such that
\[
Q=aP,\quad \int|a|\,d\mu_P=\mathbf M(Q).
\]
\end{enumerate}
\end{lemma}

\begin{proof}
We use the construction in \cite[proof of Theorem~4.5]{AK} for both currents at once. Applying \cite[Lemma~4.1]{AK} to the union of the path images carrying $\mu_P$ and $\mu_Q$, we obtain pairwise disjoint compact sets
\[
A_j=\varphi_j(K_j),
\quad K_j\subseteq\R\text{ compact},
\quad \varphi_j:K_j\to A_j\text{ bi-Lipschitz},
\]
whose union carries both measures. Indeed, the omitted set is $\HH^1$-null.

Fix one chart $\varphi:K\to A$. Extend $\varphi$ to a Lipschitz map on $\R$ by affine interpolation on the gaps and constantly beyond the extreme points of $K$. Let $\psi:E\to\R$ be a Lipschitz extension of $\varphi^{-1}$ by the McShane formula. For $Z:=\psi_\#(1_AP)$, we have
\[
\mu_Z(D)\leq\Lip(\psi)\mu_P(\varphi(D\cap K))
\quad(D\subseteq\R\text{ Borel})
\]
by \eqref{pushmass}. If $\lambda_K(D)=0$, then $\HH^1(\varphi(D\cap K))=0$. Thus $\mu_Z\ll\lambda_K$. By \cite[Theorem~3.8]{AK} there is a real function $z\in L_1(\R)$ such that
\[
Z(h,f)=\int_{\R}h(t)z(t)f'(t)\,dt.
\]
Taking $f=\id_{\R}$ in this formula and in \eqref{massY}, we obtain
\[
\left|\int_{\R}h(t)z(t)\,dt\right|\leq\int_{\R}|h|\,d\mu_Z
\quad(h\in\Lip_b(\R)).
\]
By density in $L_1(\mu_Z+|z|\,dt)$ the inequality holds for bounded Borel $h$. Choosing a Borel representative of $z$ and taking $h=1_D\operatorname{sgn}z$ for each Borel set $D$, we obtain $|z|\,dt\leq\mu_Z$. Hence $z=0$ almost everywhere outside $K$.
Since $\varphi\circ\psi=\id$ on $A$, it follows from \eqref{localY} that
\[
1_AP=\varphi_\#Z,
\quad
(1_AP)(h,f)=\int_K h(\varphi(t))z(t)(f\circ\varphi)'(t)\,dt.
\]
Let $D_A$ denote the current defined by the same integral with $z=1$, namely the push-forward by $\varphi$ of the interval current on $[\min K,\max K]$ restricted to $K$. Then
\[
\mu_{D_A}\leq\Lip(\varphi)\varphi_\#\lambda_K,
\quad
\int_A |z\circ\psi|\,d\mu_{D_A}\leq\Lip(\varphi)\int_K|z|\,dt.
\]
Let $p:=z\circ\psi$ on $A$, extended by zero elsewhere. For fixed $f$ the integral formula for $D_A$ holds for every bounded Borel first argument, since both sides define finite signed measures that agree on bounded Lipschitz functions. We may therefore insert the truncations of $p$ multiplied by $h$. Passing to the limit, we obtain
\[
(pD_A)(h,f)=\int_K h(\varphi(t))z(t)(f\circ\varphi)'(t)\,dt.
\]
The left side converges by the integrability of $p$ with respect to $\mu_{D_A}$. On the right the integrands are dominated by $\norm{h}_\infty\Lip(f)\Lip(\varphi)|z|$. Applying the same argument to $Q$ on this chart, we obtain
\[
1_AP=pD_A,\quad 1_AQ=qD_A
\quad\text{for real }p,q\in L_1(\mu_{D_A}).
\]
By Lemma~\ref{currentbd},
\begin{equation}\label{realweights}
\mu_P|_A=|p|\mu_{D_A},\quad
\mu_Q|_A=|q|\mu_{D_A},\quad
\mu_{P\pm Q}|_A=|p\pm q|\mu_{D_A}.
\end{equation}

Under the hypothesis of (i), each positive measure $\mu_P+\mu_Q-\mu_{P\pm Q}$ has total mass zero. Hence \eqref{realweights} implies
\[
|p+q|=|p-q|=|p|+|q|
\quad\Longrightarrow\quad pq=0
\quad\mu_{D_A}\text{-almost everywhere}.
\]
Taking the union of the sets $\{p\ne0\}$ over the disjoint charts proves (i).

Under the hypothesis of (ii), we have $q=0$ almost everywhere on $\{p=0\}$ with respect to $\mu_{D_A}$. On each chart let $a=q/p$ where $p\ne0$, and let $a=0$ elsewhere. By \eqref{realweights},
\[
\int_A|a|\,d\mu_P=\int_A|q|\,d\mu_{D_A}=\mu_Q(A),
\quad a(1_AP)=1_AQ.
\]
Summing over the charts proves (ii), since both series of restrictions converge in mass.
\end{proof}

Theorem~\ref{optimalY} places the range of $Q_S$ in $H(u)$. Part~(ii) of Lemma~\ref{compare} yields the reverse inclusion.

\begin{corollary}\label{rangeQS}
Let $E$ and $Y$ be as in Theorem~\ref{optimalY}. If $u\in Y$ and $S=R_Yu$, then
\[
Q_S:L_1(\mu_S)\to H(u)
\]
is a surjective linear isometry.
\end{corollary}

\begin{proof}
By Theorem~\ref{optimalY}, $Q_S$ is a linear isometry with range contained in $H(u)$. Let $v\in I(u)$ and let
\[
P:=R_Yv,\quad Q:=R_Y(u-v).
\]
Both currents are defined since $Y$ is decomposition-closed. By linearity and the defining equality for $I(u)$,
\[
S=P+Q,\quad \mathbf M(S)=\mathbf M(P)+\mathbf M(Q).
\]
The measures in $\mu_S\leq\mu_P+\mu_Q$ have the same total mass. Thus $\mu_S=\mu_P+\mu_Q$ and $\mu_P\ll\mu_S$. By Lemma~\ref{rectY}, $P$ and $S$ are rectifiable. Lemma~\ref{compare}(ii) now yields $P=aS$ for some $a\in L_1(\mu_S)$. Consequently,
\[
v=\partial P=Q_S(a).
\]
The range of $Q_S$ is closed and contains $I(u)$, so it contains $H(u)=\spn I(u)$.
\end{proof}

\subsection{From a closed current to a Jordan curve}

For an oriented rectifiable Jordan curve $\Lambda$, let $\gamma:[0,\ell]\to\Lambda$ be an arc length parametrization in the chosen direction, injective on $[0,\ell)$ with $\gamma(0)=\gamma(\ell)$. We write
\[
[\Lambda]:=[\gamma],\quad \partial[\Lambda]=0.
\]
Changing the initial point only interchanges two successive subpaths in the sum defining the current. Reversal changes its sign.

In the Euclidean plane the extreme points of the unit ball of divergence-free vector measures, for the Euclidean total variation norm, are the oriented measures of rectifiable Jordan curves divided by their lengths \cite[Proposition~6.1]{BG}. In a complete metric space, integral $1$-currents decompose into currents of injective Lipschitz arcs and simple Lipschitz loops \cite[Theorem~5.3]{BDP}. In particular, every nonzero indecomposable integral $1$-current with zero boundary is the current of a simple Lipschitz loop \cite[Corollary~5.6]{BDP}. Here we consider rectifiable currents with real coefficients. Our hypothesis concerns all integrable weights under which the current remains closed.

\begin{theorem}\label{jordan}
Let $S\in\mathbf M_1(E)$ be a nonzero rectifiable current with $\partial S=0$. Suppose that
\begin{equation}\label{constantcycle}
a\in L_1(\mu_S),\quad Q_S(a)=0
\quad\Longrightarrow\quad
a\text{ is constant }\mu_S\text{-almost everywhere}.
\end{equation}
Then there are an oriented rectifiable Jordan curve $\Lambda\subseteq E$ and a number $\alpha>0$ such that
\[
S=\alpha[\Lambda],
\quad
\mu_S=\alpha\HH^1|_\Lambda.
\]
\end{theorem}

\begin{proof}
We choose $L$ large enough to force a path in Lemma~\ref{pathsclosed} to visit some point twice. We will use \eqref{constantcycle} to show that every nontrivial closed subpath of this path has the same image.

Let $C$ be a countable union of Lipschitz path images carrying $\mu_S$. Since $\HH^1|_C$ is $\sigma$-finite and $\mu_S\ll\HH^1|_C$, we may choose a Borel density $\rho$ and let
\[
\mu_S=\rho\,\HH^1|_C,\quad
B:=\{x\in C:0<\rho(x)<\infty\}.
\]
Thus $\mu_S(E\setminus B)=0$ and $\HH^1|_B\ll\mu_S$. Choose $n\geq1$ so that $A:=\{x\in B:\rho(x)\geq 1/n\}$ has positive $\mu_S$-measure. We have $\HH^1(A)\leq n\mu_S(A)<\infty$. Now choose
\[
L>\frac{\mathbf M(S)\HH^1(A)}{\mu_S(A)}.
\]
Applying Lemma~\ref{pathsclosed} to $S$ with this $L$, we obtain from \eqref{closedaverage}
\begin{align*}
\int\theta_\#\lambda_{[0,L]}(E\setminus B)\,d\eta(\theta)=&0,\\
\int\theta_\#\lambda_{[0,L]}(A)\,d\eta(\theta)
=&\mu_S(A)>\HH^1(A)\eta(\mathcal P_L(E)).
\end{align*}
Since the first integrand vanishes almost everywhere and the second has average greater than $\HH^1(A)$, we can choose a path $\theta$ satisfying \eqref{closedparts} with $\operatorname{md}\theta=1$ almost everywhere and
\[
\mu_{[\theta]}(E\setminus B)=0,
\quad
\mu_{[\theta]}(A)>\HH^1(A).
\]
By \eqref{areacurve} and \eqref{closedparts}, for every Borel $D\subseteq E$,
\[
\mu_{[\theta]}(D)=\int_D\#\{t\in[0,L]:\theta(t)=x\}\,d\HH^1(x).
\]
In particular, $\mu_{[\theta]}\ll\HH^1|_B\ll\mu_S$. Taking $D=A$ shows that $\theta$ cannot be injective.

For any $0\leq s<r\leq L$ with $\theta(s)=\theta(r)$, let $P_{s,r}:=[\theta|_{[s,r]}]$. By \eqref{pathbd} and \eqref{closedparts},
\[
\partial P_{s,r}=0,\quad
\mathbf M(P_{s,r})=r-s>0,\quad
\mu_{P_{s,r}}\leq\mu_{[\theta]}\ll\mu_S.
\]
Since $\mu_{P_{s,r}}\ll\HH^1$ and \eqref{closedparts} shows that $\mu_{P_{s,r}}$ is concentrated on $\theta([s,r])$, the current $P_{s,r}$ is rectifiable. We can therefore apply Lemma~\ref{compare}(ii) to $S$ and $P_{s,r}$ to obtain $P_{s,r}=aS$ with $a\in L_1(\mu_S)$. Since $Q_S(a)=\partial P_{s,r}=0$, it follows from \eqref{constantcycle} that
\begin{equation}\label{closedimage}
P_{s,r}=c_{s,r}S,\quad c_{s,r}\ne0,\quad
\theta([s,r])=\supp\mu_{P_{s,r}}=\supp\mu_S.
\end{equation}
Indeed, $\theta([s,r])$ is compact and every neighborhood of a point in it has preimage of positive length in $[s,r]$. This proves the first support identity by \eqref{closedparts}.

Choose $t_1<t_2$ with $\theta(t_1)=\theta(t_2)=p$. Since $\mathbf M(P_{t_1,t_2})>0$, the open set
\[
\{t\in(t_1,t_2):\theta(t)\ne p\}
\]
is nonempty. For any component $(s,r)$ of this set, $\theta(s)=\theta(r)=p$. If $s<s'<r'<r$ and $\theta(s')=\theta(r')$, then \eqref{closedimage} implies
\[
p\in\theta([s,r])=\theta([s',r']),
\]
contrary to the choice of $(s,r)$. Hence $\Lambda:=\theta([s,r])$ is a Jordan curve. For every nondegenerate $[a,b]\subseteq[s,r]$, \eqref{closedparts} and the $1$-Lipschitz property imply
\[
b-a=\mathbf M([\theta|_{[a,b]}])\leq \ell(\theta|_{[a,b]})\leq b-a,
\]
where $\ell$ denotes path length and the first inequality is the path mass estimate in \cite[Section~2]{PSZ}. Thus $\theta|_{[s,r]}$ is parametrized by arc length. The multiplicity is one except at $p$, and \eqref{areacurve} yields
\[
\mu_{P_{s,r}}=\theta_\#\lambda_{[s,r]}=\HH^1|_\Lambda.
\]
Orienting $\Lambda$ so that $[\Lambda]=\operatorname{sgn}(c_{s,r})P_{s,r}$, we obtain the conclusion from \eqref{closedimage} with $\alpha=1/|c_{s,r}|$.
\end{proof}

\section{Proof of Theorem~\ref{L1.1}}\label{S4}

We shall carry out the construction for two Banach spaces. Let $E$ and $X$ be real Banach spaces of dimension at least two and let
\[
T:\F(E)\to\F(X)
\]
be a surjective linear isometry. We use superscripts $E$ and $X$ on evaluations, two-point differences and normalized molecules to distinguish the two spaces. We first assume that both spaces are separable. The lines and triangles lie in $E$ and the currents are defined on $X$.

\subsection{An optimal current for each segment}\label{S4.1}

For each affine line $\Gamma\subseteq E$ fix a parametrization
\[
\gamma(t)=x_0+t\xi\quad(t\in\R),\quad \norm{\xi}=1,
\]
and let $J_\Gamma$ be the isometry of Lemma~\ref{lineLone}. We also fix a sequence of pairwise disjoint compact nowhere dense sets $K_j\subseteq\R$ such that
\[
\lambda\Big(\R\setminus\bigcup_{j\geq1}K_j\Big)=0,
\]
where $\lambda$ denotes Lebesgue measure. For each $k\in\mathbb Z$ start with $R=[k,k+1)$. Whenever $\lambda(R)>0$, choose a compact set $C\subseteq R$ with $\lambda(C)>\lambda(R)/2$. Take a dense open set $U$ with $\lambda(U)<\lambda(C)-\lambda(R)/2$. Then $K:=C\setminus U$ is compact and nowhere dense, and $\lambda(R\setminus K)<\lambda(R)/2$. Repeating the construction on $R\setminus K$ leaves a null set in each interval.

The next lemma explains why the choice of currents can be made consistently along a whole line. We will use the same operator $P_\Gamma$ for all subsegments, with either orientation.

\begin{lemma}\label{L4.1}
There is a linear isometry $P_\Gamma$ from $D(\Gamma)$ into the space of rectifiable real one-dimensional currents on $X$ with the mass norm such that
\[
\partial P_\Gamma u=Tu\quad(u\in D(\Gamma)).
\]
For a compact interval $I=[s,r]$ let
\[
V_I^\Gamma:=P_\Gamma(J_\Gamma 1_I).
\]
For every $a\in L_1(\mu_{V_I^\Gamma})$ we have
\begin{equation}\label{weightedEdge}
v:=T^{-1}\partial(aV_I^\Gamma)\in J_\Gamma L_1(I),\quad
P_\Gamma v=aV_I^\Gamma.
\end{equation}
\end{lemma}

\begin{proof}
Let $J:=J_\Gamma$. By Lemma~\ref{pieces} and the identity $T(I(u))=I(Tu)$, each subspace
\[
Y_j:=T(J L_1(K_j))
\]
is decomposition-closed and linearly isometric to $L_1(K_j)$. Apply Theorem~\ref{optimalY} and Lemma~\ref{rectY} in $X$ and define
\begin{equation}\label{lineSelection}
P_\Gamma(Jh):=\sum_{j\geq1}R_{Y_j}T\big(J(h1_{K_j})\big)
\quad(h\in L_1(\R)).
\end{equation}
The sum of the masses is $\sum_j\norm{h1_{K_j}}_1=\norm{h}_1$. Thus the series converges in mass, its sum is rectifiable and $P_\Gamma$ is linear. By Lemma~\ref{currentbd} we can take boundaries term by term, so $\partial P_\Gamma(Jh)=TJh$. Hence
\[
\norm{h}_1=\norm{TJh}\leq\mathbf M(P_\Gamma(Jh))\leq\norm{h}_1.
\]

Fix $I$ and let
\[
u_j:=J1_{I\cap K_j},\quad V_j:=R_{Y_j}Tu_j,\quad V:=V_I^\Gamma.
\]
Since $\mu_V\leq\sum_j\mu_{V_j}$ and both measures have mass $r-s$, we have $\mu_V=\sum_j\mu_{V_j}$. For $a\in L_1(\mu_V)$ let $v_j:=T^{-1}\partial(aV_j)$. Theorem~\ref{optimalY}, the identity $T(H(u_j))=H(Tu_j)$ and Lemma~\ref{pieces} yield
\[
v_j\in H(u_j)=J L_1(I\cap K_j),\quad R_{Y_j}Tv_j=aV_j.
\]
Consequently only the $j$th term of \eqref{lineSelection} can contribute to $P_\Gamma v_j$, so $P_\Gamma v_j=aV_j$. Moreover,
\[
\sum_j\norm{v_j}=\sum_j\int_X|a|\,d\mu_{V_j}=\int_X|a|\,d\mu_V<\infty.
\]
For bounded $a$ we have $\sum_j aV_j=aV$ by continuity of multiplication in mass. For arbitrary $a$, let $a_n=\max(-n,\min(a,n))$. Since
\[
\sum_j\mathbf M((a-a_n)V_j)=\int_X|a-a_n|\,d\mu_V\to0,
\]
the same identity holds. We obtain
\[
T^{-1}\partial(aV)=\sum_jv_j\in J L_1(I),\quad
P_\Gamma\Big(\sum_jv_j\Big)=aV.
\]
This proves \eqref{weightedEdge}.
\end{proof}

In particular, for $I=[s,r]$ we have
\begin{equation}\label{edgeMass}
\partial V_I^\Gamma=T e^E_{\gamma(r),\gamma(s)},\quad
\mathbf M(V_I^\Gamma)=r-s.
\end{equation}
Reversing the endpoints changes the sign of the current. Neither the construction nor \eqref{weightedEdge} requires uniqueness of the optimal current for the entire segment.

We next separate the mass measures of segments that have at most one point in common.

\begin{lemma}\label{L4.2}
Let $I_1,I_2$ be compact intervals on the parameter axes of $\Gamma_1,\Gamma_2$, respectively. If the two segments meet in at most one point, then
\[
\mu_{V_{I_1}^{\Gamma_1}}\perp\mu_{V_{I_2}^{\Gamma_2}}.
\]
In particular, if $J\subseteq I$ are compact intervals on the same parameter axis, there is a Borel set $B\subseteq X$ such that
\begin{equation}\label{edgeRestriction}
V_J^\Gamma=1_B V_I^\Gamma,\quad
\mu_{V_J^\Gamma}=1_B\mu_{V_I^\Gamma}.
\end{equation}
\end{lemma}

\begin{proof}
We first record how mass measures add. If the mass measures of $P_1,\ldots,P_m\in\mathbf M_1(X)$ are mutually singular in pairs, then
\[
\mu_P=\sum_{k=1}^m\mu_{P_k},\quad P:=\sum_{k=1}^m P_k.
\]
Indeed, choose pairwise disjoint Borel sets $B_k$ carrying $\mu_{P_k}$, respectively. Since $\mu_P\leq\sum_k\mu_{P_k}$, their union carries $\mu_P$. By Lemma~\ref{currentbd},
\[
1_{B_k}P=P_k,\quad 1_{B_k}\mu_P=\mu_{P_k}.
\]
Summing the second identity proves the assertion.

For two subintervals with disjoint interiors on one line, we use the isometry $P_\Gamma J_\Gamma$ to obtain
\[
\mathbf M(V_{I_1}^\Gamma\pm V_{I_2}^\Gamma)
=\norm{1_{I_1}\pm1_{I_2}}_1=|I_1|+|I_2|.
\]
Mutual singularity follows from Lemma~\ref{compare}(i). For any finite partition of an interval $I$ into subintervals $I_k$, linearity and mutual singularity imply
\begin{equation}\label{edgePartition}
V_I^\Gamma=\sum_k V_{I_k}^\Gamma,\quad
\mu_{V_I^\Gamma}=\sum_k\mu_{V_{I_k}^\Gamma}.
\end{equation}
For \eqref{edgeRestriction}, take a partition with $J$ as one of its members and restrict the sum to disjoint Borel sets carrying the summands. The current associated with a degenerate interval is zero.

Now suppose the lines are distinct and the distance $\rho$ between the two segments is positive. Partition each segment into finitely many pieces of length at most $\rho$. Choose one piece from each partition. For $i=1,2$, let $q_i$ and $p_i$ be the initial and final points of the piece on $\Gamma_i$, respectively, and set
\[
l_i:=\norm{p_i-q_i},\quad u_i:=e^E_{p_i,q_i},\quad W_i:=P_{\Gamma_i}u_i
\quad(i=1,2).
\]
For $\varepsilon=\pm1$, let $\varepsilon_1:=1$, $\varepsilon_2:=\varepsilon$ and prescribe
\[
f(p_i)=\varepsilon_i\frac{l_i}{2},\quad
f(q_i)=-\varepsilon_i\frac{l_i}{2}\quad(i=1,2).
\]
Values at points on different pieces differ by at most $(l_1+l_2)/2\leq\rho$. Thus these data extend to a $1$-Lipschitz function on $E$. Subtracting its value at $0$ and testing against $u_1+\varepsilon u_2$, we obtain
\[
l_1+l_2=\norm{T(u_1+\varepsilon u_2)}
\leq\mathbf M(W_1+\varepsilon W_2)\leq l_1+l_2.
\]
Lemma~\ref{compare}(i) yields $\mu_{W_1}\perp\mu_{W_2}$. Summing over the two partitions by \eqref{edgePartition} proves the assertion in this case.

If the segments meet, let $\gamma_1(t_0)$ be their common point. Let
\[
A_n:=I_1\setminus\Big(t_0-\frac{1}{n},t_0+\frac{1}{n}\Big),\quad
W_n:=P_{\Gamma_1}(J_{\Gamma_1}1_{A_n}).
\]
The set $A_n$ is a union of at most two compact intervals. The image of each has positive distance from the second segment, so $\mu_{W_n}\perp\mu_{V_{I_2}^{\Gamma_2}}$. Moreover,
\[
\mathbf M(W_n-V_{I_1}^{\Gamma_1})=\norm{1_{A_n}-1_{I_1}}_1\leq\frac{2}{n}.
\]
For each $n$ choose a Borel set $B_n$ carrying $\mu_{W_n}$ with $\mu_{V_{I_2}^{\Gamma_2}}(B_n)=0$. Let $B:=\bigcup_n B_n$. Then $\mu_{V_{I_2}^{\Gamma_2}}(B)=0$ and $\mu_{W_n}(X\setminus B)=0$ for every $n$. Applying the estimate $|\mu_P-\mu_Q|\leq\mu_{P-Q}$ from Section~\ref{S2} to $P=V_{I_1}^{\Gamma_1}$ and $Q=W_n$, we obtain
\[
\mu_{V_{I_1}^{\Gamma_1}}(X\setminus B)
\leq\mathbf M(V_{I_1}^{\Gamma_1}-W_n)
\leq\frac{2}{n}.
\]
Letting $n\to\infty$, we obtain $\mu_{V_{I_1}^{\Gamma_1}}\perp\mu_{V_{I_2}^{\Gamma_2}}$.
\end{proof}

\subsection{From triangles to Jordan curves}\label{S4.2}

An ordered triangle in $E$ will always have three affinely noncollinear vertices $x_1,x_2,x_3$. We allow equality in the metric triangle inequality. With $x_4=x_1$, denote by $\Gamma_i$ the line through $x_i$ and $x_{i+1}$ and let
\[
u_i:=e^E_{x_{i+1},x_i},\quad W_i:=P_{\Gamma_i}u_i,\quad S:=W_1+W_2+W_3.
\]
We shall apply Theorem~\ref{jordan} by showing that every $a\in L_1(\mu_S)$ with $\partial(aS)=0$ is constant $\mu_S$-almost everywhere.

\begin{lemma}\label{L4.3}
For every such triangle, there exist $\alpha>0$, an oriented rectifiable Jordan curve $\Lambda\subseteq X$ and pairwise disjoint Borel sets $A_i\subseteq\Lambda$ such that
\[
S=\alpha[\Lambda],\quad W_i=1_{A_i}S,\quad
\mu_{W_i}=\alpha\HH^1|_{A_i}\quad(1\leq i\leq3).
\]
In particular,
\[
\alpha\HH^1(\Lambda)=\sum_{i=1}^3\norm{x_{i+1}-x_i}.
\]
\end{lemma}

\begin{proof}
By Lemma~\ref{L4.2}, the $\mu_{W_i}$ are mutually singular in pairs. Thus
\[
\mu_S=\sum_{i=1}^3\mu_{W_i},\quad S\ne0,\quad
\partial S=T\Big(\sum_{i=1}^3u_i\Big)=0.
\]
Let $a\in L_1(\mu_S)$ satisfy $\partial(aS)=0$. For each side let $I_i$ be its parameter interval in the fixed parametrization $\gamma_i$ of $\Gamma_i$ and choose $\sigma_i\in\{-1,1\}$ so that
\[
W_i=\sigma_i V_{I_i}^{\Gamma_i},\quad
\mu_{V_{I_i}^{\Gamma_i}}=\mu_{W_i}\leq\mu_S.
\]
We may therefore apply \eqref{weightedEdge} with the weight $\sigma_i a$. Since the three weighted boundaries sum to zero, we obtain
\[
v_i=T^{-1}\partial(aW_i)\in D([x_i,x_{i+1}]),\quad
P_{\Gamma_i}v_i=aW_i,\quad \sum_{i=1}^3v_i=0,
\]
where $[x_i,x_{i+1}]$ denotes the affine segment. Let
\[
l_i:=\norm{x_{i+1}-x_i},\quad
\widetilde\gamma_i(t):=x_i+\frac{t}{l_i}(x_{i+1}-x_i)\quad(0\leq t\leq l_i).
\]
By Lemma~\ref{lineLone}, after a translation and possibly a reversal of the parameter, there exists $h_i\in L_1[0,l_i]$ such that
\[
\langle f,v_i\rangle=\int_0^{l_i}h_i(t)(f\circ\widetilde\gamma_i)'(t)\,dt
\quad(f\in\Lipz(E)).
\]
This change of variable leaves the choice of $P_{\Gamma_i}$ unchanged.

Fix $i$ and $\phi\in C_c^\infty(0,l_i)$. Prescribe $\phi\circ\widetilde\gamma_i^{-1}$ on the $i$th side and zero on the other two sides. These data are Lipschitz since the image of $\supp\phi$ has positive distance from the other sides when $\phi\ne0$. Let $F$ be a Lipschitz extension of these data to $E$ and let $f:=F-F(0)$. Only the $i$th side contributes to the pairing with $\sum_jv_j$, whence
\[
0=\Big\langle f,\sum_jv_j\Big\rangle=\int_0^{l_i}h_i(t)\phi'(t)\,dt.
\]
To see directly that $h_i$ is constant almost everywhere, fix $\eta\in C_c^\infty(0,l_i)$ with $\int_0^{l_i}\eta=1$. For every $\psi\in C_c^\infty(0,l_i)$ the function
\[
\phi(t):=\int_0^t\Bigl(\psi(s)-\eta(s)\int_0^{l_i}\psi(r)\,dr\Bigr)\,ds
\]
belongs to $C_c^\infty(0,l_i)$. Substitution yields
\[
\int_0^{l_i} h_i\psi=k_i\int_0^{l_i}\psi,\quad
k_i:=\int_0^{l_i}h_i\eta.
\]
Hence $h_i=k_i$ almost everywhere and $v_i=k_i u_i$. In the relation
\[
\sum_{i=1}^3 k_i\big(\delta^E(x_{i+1})-\delta^E(x_i)\big)=0
\]
the coefficients at the vertices sum to zero. They must all vanish, since arbitrary real data on the three vertices extend to a Lipschitz function on $E$ and subtracting a constant leaves the pairing unchanged. Hence $k_1=k_2=k_3=k$ for some $k\in\R$. By linearity of $P_{\Gamma_i}$ we have $aW_i=kW_i$ for every $i$. Thus $aS=kS$ and
\[
\int_X|a-k|\,d\mu_S=\mathbf M((a-k)S)=0.
\]
Thus $S$ satisfies \eqref{constantcycle} and is rectifiable by Lemma~\ref{L4.1}. Applying Theorem~\ref{jordan}, we obtain $S=\alpha[\Lambda]$ for a suitable orientation and $\alpha>0$. Restricting to disjoint Borel subsets of $\Lambda$ carrying the three mass measures yields the stated formulas. The length identity follows from \eqref{edgeMass}.
\end{proof}

We now fix one side of the triangle and vary the third vertex. For a line $\Gamma$ and a nondegenerate compact interval $I$ on its parameter axis, let
\[
\mu_I:=\mu_{V_I^\Gamma},\quad K_I:=\supp\mu_I.
\]

\begin{lemma}\label{L4.4}
For each line $\Gamma$ there is a number $\alpha_\Gamma>0$ such that every triangle with a side on $\Gamma$ has coefficient $\alpha_\Gamma$ in Lemma~\ref{L4.3}. For each $I$ as above, orient the side $\gamma(I)$ in the direction of increasing parameter. Then the corresponding curve $\Lambda$ and Borel set $A\subseteq\Lambda$ satisfy
\[
V_I^\Gamma=\alpha_\Gamma 1_A[\Lambda],\quad
\mu_I=\alpha_\Gamma\HH^1|_A.
\]
Moreover,
\[
\operatorname{diam}K_I\leq\frac{|I|}{\alpha_\Gamma}.
\]
\end{lemma}

\begin{proof}
Complete $\gamma(I)$ to a triangle and let $\alpha,\Lambda,A$ be as in Lemma~\ref{L4.3}. For a nondegenerate compact interval $J\subseteq I$, take any triangle with side $\gamma(J)$ and denote its coefficient and corresponding set by $\alpha'$ and $A'$. By \eqref{edgeRestriction}, there is a Borel set $B$ such that
\[
\alpha'\HH^1|_{A'}=\mu_J=1_B\mu_I=\alpha\HH^1|_{A\cap B}.
\]
This measure has mass $|J|>0$ by \eqref{edgeMass}. It is carried by $A'\cap A\cap B$, so comparison on this intersection yields $\alpha'=\alpha$. This also applies when $J=I$. Reversing a side leaves its mass measure unchanged, and any two compact intervals lie in a common compact interval. Thus the coefficient depends only on $\Gamma$.

Let $I=[s,r]$ and $\epsilon>0$. Since $\dim E\geq2$, we can choose a third vertex $z\notin\Gamma$ with $\norm{z-\gamma(s)}=\epsilon$. The resulting Jordan curve $\Lambda_\epsilon$ contains $K_I$, and by Lemma~\ref{L4.3},
\[
\alpha_\Gamma\HH^1(\Lambda_\epsilon)
=|I|+\epsilon+\norm{z-\gamma(r)}\leq 2|I|+2\epsilon.
\]
The distance between any two distinct points of $\Lambda_\epsilon$ is at most the length of the shorter of the two arcs joining them. Hence
\[
\operatorname{diam}K_I\leq\operatorname{diam}\Lambda_\epsilon
\leq\frac{1}{2}\HH^1(\Lambda_\epsilon)
\leq\frac{|I|+\epsilon}{\alpha_\Gamma}.
\]
Both $K_I$ and $\alpha_\Gamma$ are independent of $\epsilon$, so we may let $\epsilon\to0$.
\end{proof}

\subsection{From segments to normalized molecules}\label{S4.3}

We use the diameter estimate twice, first to prove that $K_I$ is connected and then to estimate its length.

\begin{lemma}\label{L4.5}
Let $I,\Gamma,\Lambda$ be as in Lemma~\ref{L4.4}. Then $K_I$ is a nondegenerate proper closed subarc of $\Lambda$, and
\begin{equation}\label{edgeSupport}
V_I^\Gamma=\alpha_\Gamma 1_{K_I}[\Lambda],\quad
\mu_I=\alpha_\Gamma\HH^1|_{K_I}.
\end{equation}
\end{lemma}

\begin{proof}
Each $K_I$ is a nonempty compact subset of $\Lambda$, since $\mu_I$ is carried by $\Lambda$ and has mass $|I|$. Divide $I$ into $n\geq2$ consecutive closed intervals $J_1,\ldots,J_n$ of length $h=|I|/n$. The support of a finite sum of positive measures is the union of their supports. Applying \eqref{edgePartition} to $I$ and to each pair of consecutive intervals, we obtain
\begin{equation}\label{supportPartition}
K_I=\bigcup_{j=1}^n K_{J_j},\quad
K_{J_j}\cup K_{J_{j+1}}=K_{J_j\cup J_{j+1}}\quad(1\leq j<n).
\end{equation}
Suppose that $K_I=C\cup D$ for two disjoint nonempty compact sets $C,D$. Choose $n$ so large that $2h/\alpha_\Gamma<\operatorname{dist}(C,D)$. By Lemma~\ref{L4.4} and \eqref{supportPartition},
\[
\operatorname{diam}(K_{J_j}\cup K_{J_{j+1}})
\leq\frac{2h}{\alpha_\Gamma}<\operatorname{dist}(C,D)\quad(1\leq j<n).
\]
Thus each consecutive pair lies entirely in $C$ or entirely in $D$. Since every $K_{J_j}$ is nonempty, all of them lie in the same set, contrary to \eqref{supportPartition}. Hence $K_I$ is connected.

For the cover in \eqref{supportPartition}, Lemma~\ref{L4.4} also yields
\[
\max_{1\leq j\leq n}\operatorname{diam}K_{J_j}\leq\frac{h}{\alpha_\Gamma},\quad
\sum_{j=1}^n\operatorname{diam}K_{J_j}\leq\frac{|I|}{\alpha_\Gamma}.
\]
As $n\to\infty$, the maximum diameter tends to zero. By the definition of Hausdorff measure and the fact that $K_I$ carries $\mu_I$,
\[
\HH^1(K_I)\leq\frac{|I|}{\alpha_\Gamma}
=\frac{\mu_I(K_I)}{\alpha_\Gamma}=\HH^1(A\cap K_I)=\HH^1(A),
\]
where $A$ is as in Lemma~\ref{L4.4}. Thus $\HH^1(A\mathbin{\triangle} K_I)=0$. Since $\mu_{[\Lambda]}=\HH^1|_\Lambda$, we may replace $A$ by $K_I$ in both identities of Lemma~\ref{L4.4}, proving \eqref{edgeSupport}.

For $I=[s,r]$, \eqref{edgeMass} implies
\[
\partial V_I^\Gamma=T e^E_{\gamma(r),\gamma(s)}\ne0.
\]
As $\partial[\Lambda]=0$, it follows from \eqref{edgeSupport} that $K_I\ne\Lambda$. Removing a point of $\Lambda\setminus K_I$ identifies the rest of the curve with an open interval. The compact connected set $K_I$ corresponds to a closed interval, which is nondegenerate since $\HH^1(K_I)>0$.
\end{proof}

We can now identify the images of normalized molecules by taking boundaries.

\begin{proposition}\label{L4.6}
Let $E$ and $X$ be separable real Banach spaces of dimension at least two. Every surjective linear isometry $T:\F(E)\to\F(X)$ satisfies
\[
T(\Mol(E))=\Mol(X).
\]
\end{proposition}

\begin{proof}
Let $x,y\in E$ be distinct and let $\Gamma$ be the line through them. Interchanging $x$ and $y$ if necessary, we may assume that $x=\gamma(r)$ and $y=\gamma(s)$ with $s<r$. For $I=[s,r]$, take $\Lambda$ as in Lemma~\ref{L4.5}. Choose an oriented arc length parametrization $\theta$ of $\Lambda$ starting outside $K_I$. Since $K_I$ is a closed subarc, we have
\[
\theta^{-1}(K_I)=[u,v],\quad 1_{K_I}[\Lambda]=[\theta|_{[u,v]}].
\]
Let $q:=\theta(u)$ and $p:=\theta(v)$. By \eqref{edgeMass}, \eqref{edgeSupport} and \eqref{pathbd},
\[
T e^E_{x,y}=\partial V_I^\Gamma
=\alpha_\Gamma\partial(1_{K_I}[\Lambda])=\alpha_\Gamma e^X_{p,q}.
\]
Taking norms and then normalizing, we obtain
\[
\norm{x-y}=\alpha_\Gamma\norm{p-q},\quad Tm^E_{x,y}=m^X_{p,q}.
\]
Reversing the pair yields $Tm^E_{y,x}=m^X_{q,p}$. Thus $T(\Mol(E))\subseteq\Mol(X)$. Applying the same argument to $T^{-1}:\F(X)\to\F(E)$ yields the reverse inclusion.
\end{proof}

\subsection{The two-point formula without separability}\label{S4.4}

To remove the separability assumption, we choose separable subspaces simultaneously for $T$ and $T^{-1}$.

\begin{proposition}\label{L4.7}
Let $E$ and $X$ be real Banach spaces of dimension at least two. For every surjective linear isometry $T:\F(E)\to\F(X)$ there exist $c\in\R\setminus\{0\}$ and a surjection $g:E\to X$ such that
\begin{equation}\label{generalDifferences}
T e^E_{x,y}=c\,e^X_{g(x),g(y)},\quad
\norm{x-y}=|c|\norm{g(x)-g(y)}\quad(x,y\in E).
\end{equation}
Conversely, if a nonzero real number $c$ and a surjection $g:E\to X$ satisfy the distance identity in \eqref{generalDifferences}, the formula for $T$ extends uniquely to a surjective linear isometry from $\F(E)$ onto $\F(X)$.
\end{proposition}

\begin{proof}
For finite sets $A\subseteq E$ and $B\subseteq X$, we first find closed separable linear subspaces $E_0\subseteq E$ and $X_0\subseteq X$, both of dimension at least two, such that
\begin{equation}\label{separablePair}
A\subseteq E_0,\quad B\subseteq X_0,\quad T(\F(E_0))=\F(X_0).
\end{equation}
As in Section~\ref{S2}, we use the McShane extension to identify the free space over each subspace with its canonical isometric copy in the ambient free space. Start with finite-dimensional subspaces $E_1,X_1$ of dimension at least two containing $A,B$, respectively. Once $E_n,X_n$ have been chosen, take countable dense sets $D_n\subseteq E_n$ and $F_n\subseteq X_n$. Approximate each of the vectors
\[
T\delta^E(x)\quad(x\in D_n),\quad T^{-1}\delta^X(p)\quad(p\in F_n)
\]
by a sequence of finite linear combinations of evaluation vectors. Let $B_n\subseteq X$ and $A_n\subseteq E$ be the countable sets of points used in the first and second families of approximations, respectively. Let
\[
X_{n+1}:=\spn(X_n\cup B_n),\quad E_{n+1}:=\spn(E_n\cup A_n).
\]
These spaces are separable. By density of the linear spans of the evaluations on $D_n$ and $F_n$,
\[
T(\F(E_n))\subseteq\F(X_{n+1}),\quad T^{-1}(\F(X_n))\subseteq\F(E_{n+1}).
\]
Let
\[
E_0:=\overline{\bigcup_{n\geq1}E_n},\quad X_0:=\overline{\bigcup_{n\geq1}X_n}.
\]
Since the evaluation maps are continuous, $\bigcup_n\F(E_n)$ is dense in $\F(E_0)$ and $\bigcup_n\F(X_n)$ is dense in $\F(X_0)$. The two inclusions therefore imply \eqref{separablePair}.

By \eqref{separablePair}, we may apply Proposition~\ref{L4.6} to the restriction of $T$ and obtain
\[
T(\Mol(E_0))=\Mol(X_0).
\]
Taking $A=\{x,y\}$ for any distinct $x,y\in E$ proves $T(\Mol(E))\subseteq\Mol(X)$. Taking $B=\{p,q\}$ for any distinct $p,q\in X$ proves the reverse inclusion. Since $E$ and $X$ are complete, we can now apply \cite[Proposition~3.7]{APS}. There are a surjection $g:E\to X$, a number $\rho>0$ and a sign $\varepsilon\in\{-1,1\}$ such that
\[
\norm{g(x)-g(y)}=\rho\norm{x-y},\quad
T e^E_{x,y}=\frac{\varepsilon}{\rho}e^X_{g(x),g(y)}\quad(x,y\in E).
\]
Thus \eqref{generalDifferences} holds with $c=\varepsilon/\rho$.

Conversely, the distance identity makes the surjection $g$ injective. The maps
\[
x\mapsto c\,e^X_{g(x),g(0)},\quad
p\mapsto \frac{1}{c}e^E_{g^{-1}(p),g^{-1}(0)}
\]
are isometric embeddings taking the respective origins to zero. By the universal property they induce contractions $T:\F(E)\to\F(X)$ and $S:\F(X)\to\F(E)$. On two-point differences we have
\[
ST e^E_{x,y}=e^E_{x,y},\quad TS e^X_{p,q}=e^X_{p,q}.
\]
By density, $ST=\id_{\F(E)}$ and $TS=\id_{\F(X)}$. Since the two contractions are inverses, $T$ is a surjective linear isometry. Uniqueness follows from density.
\end{proof}

\begin{proof}[Proof of Theorem~\ref{L1.1}]
Take $X=E$ in Proposition~\ref{L4.7} and let
\[
a:=|c|,\quad \varepsilon:=\frac{c}{|c|}.
\]
The second identity in \eqref{generalDifferences} says that $g$ is an $a$-dilation, and the first is \eqref{E1.2}. The converse follows from the same proposition with $c=\varepsilon a$.
\end{proof}

\subsection{Consequences and the one-dimensional case}

We first express the isometries in Proposition~\ref{L4.7} in terms of affine similarities.

\begin{corollary}\label{L4.8}
Let $E$ and $X$ be real Banach spaces, each of dimension at least two. Every surjective linear isometry $T:\F(E)\to\F(X)$ has the form
\[
T(\delta^E(x))=\varepsilon a\bigl(\delta^X(a^{-1}Ux+b)-\delta^X(b)\bigr)
\quad(x\in E),
\]
where $\varepsilon\in\{-1,1\}$, $a>0$, $b\in X$ and $U:E\to X$ is a surjective linear isometry. Conversely, each such prescription extends uniquely to a surjective linear isometry from $\F(E)$ onto $\F(X)$.
\end{corollary}

\begin{proof}
By Proposition~\ref{L4.7}, there are $c\ne0$ and a surjection $g:E\to X$ satisfying \eqref{generalDifferences}. Let
\[
a:=|c|,\quad \varepsilon:=\frac{c}{|c|},\quad b:=g(0),\quad U(x):=a(g(x)-b).
\]
Then $U:E\to X$ is a surjective isometry fixing $0$ and hence is linear by \cite{MU}. Substituting $g(x)=a^{-1}Ux+b$ into \eqref{generalDifferences} with $y=0$, we obtain the formula. Conversely, this choice of $g$ satisfies the distance identity in \eqref{generalDifferences} with $c=\varepsilon a$. The required extension now follows from Proposition~\ref{L4.7}.
\end{proof}

For $X=E$ this is the affine form of Theorem~\ref{L1.1}. If we ask only whether the two free spaces are linearly isometric, we can dispense with the dimension assumption.

\begin{corollary}\label{L4.9}
Let $E$ and $X$ be arbitrary real Banach spaces. Then $\F(E)$ and $\F(X)$ are linearly isometric if and only if $E$ and $X$ are linearly isometric.
\end{corollary}

\begin{proof}
Linearizing a surjective linear isometry $U:E\to X$ and its inverse, we obtain mutually inverse contractions between $\F(E)$ and $\F(X)$. Thus the free spaces are linearly isometric.

Conversely, suppose that $\F(E)$ and $\F(X)$ are linearly isometric. If both $E$ and $X$ have dimension at least two, apply Corollary~\ref{L4.8}. Since $\delta$ is an isometric embedding, $\F(E)=\{0\}$ if and only if $E=\{0\}$, and similarly for $X$.

It remains to consider the case in which one space, say $E$, has dimension one. By Lemma~\ref{lineLone}, $\F(E)$ is linearly isometric to $L_1(\R)$. Thus $\F(X)$ embeds linearly and isometrically into $L_1(\R)$, so $X$ embeds isometrically into an $\R$-tree by \cite[Theorem~4.2]{Godard}. If $\dim X\geq2$, three affinely noncollinear points would produce two distinct simple arcs with the same endpoints, as in the proof of Lemma~\ref{classesY}. Hence $X$ is one-dimensional and is linearly isometric to $E$.
\end{proof}

The strongly unique predual theorem now allows us to pass from $\F(E)$ to its dual.

\begin{corollary}\label{L4.10}
Every space $E$ as in Theorem~\ref{L1.1} is strongly Lipschitz-free rigid in the sense of \cite[Definition~4.1]{CDT}. More precisely, the surjective linear isometries $S$ of $\Lipz(E)$ are exactly the operators of the form
\[
(Sf)(x)=\varepsilon a\bigl(f(g(x))-f(g(0))\bigr)
\quad(f\in\Lipz(E),\ x\in E),
\]
where $\varepsilon\in\{-1,1\}$, $a>0$ and $g:E\to E$ is a surjective $a$-dilation.
\end{corollary}

\begin{proof}
Let $S$ be a surjective linear isometry of $\Lipz(E)$. By \cite[Theorem~1.1]{ACV}, $\F(E)$ is the strongly unique predual of $\Lipz(E)$. Hence both $S$ and $S^{-1}$ are weak$^*$ continuous for the canonical predual $\F(E)$. Their preadjoints are inverse contractions. Thus $S=T^*$ for a surjective linear isometry $T$ of $\F(E)$. Applying Theorem~\ref{L1.1} with $y=0$, we obtain
\[
(Sf)(x)=\langle f,T\delta(x)\rangle
=\varepsilon a\bigl(f(g(x))-f(g(0))\bigr).
\]
Conversely, every operator of this form is the adjoint of the surjective linear isometry supplied by Theorem~\ref{L1.1}.
\end{proof}

\begin{remark}
The dimension assumption in Theorem~\ref{L1.1} is necessary. On $\R$, define
\[
\sigma(t):=\begin{cases}
t+2,&t\in(0,1),\\
t-2,&t\in(2,3),\\
t,&\text{otherwise}.
\end{cases}
\]
This measure-preserving involution induces the surjective linear isometry $h\mapsto h\circ\sigma$ of $L_1(\R)$. Taking $E=\R$ and $\gamma(t)=t$ in Lemma~\ref{lineLone}, we obtain an isometry $J:L_1(\R)\to\F(\R)$ under which two-point differences correspond to signed interval indicators. However,
\[
1_{(0,\frac{3}{2})}\circ\sigma=1_{(1,\frac{3}{2})}+1_{(2,3)}\quad\text{a.e.}
\]
The two intervals on the right are separated by a gap of positive length, so the sum of their indicators cannot agree almost everywhere with a scalar multiple of an interval indicator. Hence the induced isometry fails to preserve two-point directions, and $\R$ is not Lipschitz-free rigid.
\end{remark}

\par\medskip
\noindent\begin{minipage}{\linewidth}
\noindent\textbf{AI statement.}
During the preparation of this paper, the authors used GPT-6 Astra  to assist with language editing, literature searches, and the development and verification of mathematical arguments, including the extension of the main theorem from finite dimensional Banach spaces to arbitrary Banach spaces of dimension at least two. The authors take full responsibility for the content of this paper.
\end{minipage}
\par

\end{document}